\documentclass[11pt,a4paper]{article}
\usepackage[margin=27mm]{geometry}
\usepackage[T1]{fontenc}
\usepackage{lmodern}
\usepackage{amsmath,amssymb,amsthm,mathtools}
\numberwithin{equation}{section}
\usepackage{microtype}
\usepackage{needspace}
\usepackage{hyperref}
\usepackage{empheq}
\hypersetup{colorlinks=true,linkcolor=black,citecolor=black,urlcolor=blue,
	pdftitle={Embeddings of simple $n$-Lie algebras into derived central quotients of Cantarini--Kac algebras of type~$S$}}
\newtheorem{theorem}{Theorem}[section]
\newtheorem{proposition}[theorem]{Proposition}
\newtheorem{lemma}[theorem]{Lemma}
\newtheorem{corollary}[theorem]{Corollary}
\theoremstyle{definition}
\newtheorem{definition}[theorem]{Definition}
\newtheorem{example}[theorem]{Example}
\newtheorem{remark}[theorem]{Remark}

\newcommand{\End}{\operatorname{End}}

\newcommand{\Der}{\operatorname{Der}}
\newcommand{\Inder}{\operatorname{Inder}}
\newcommand{\Cent}{\operatorname{Cent}}
\newcommand{\Span}{\operatorname{Span}}

\newcommand{\id}{\operatorname{id}}
\allowdisplaybreaks[1]

\title{Embeddings of simple $n$-Lie algebras into derived central quotients of Cantarini--Kac algebras of type~$S$}

\author{Luisa M. Camacho, Xinru Cao, Bakhrom A. Omirov, and Yuhui Tan}
\date{}
\begin{document}
	\maketitle
	
	\begin{abstract}
		It is established that for every unital simple generalized Poisson $n$-Lie algebra $\mathcal{GP}$ ($n\geq 3$), its  derived central quotient is a simple $n$-Lie algebra. We realize the underlying $n$-Lie algebra of $\mathcal{GP}$ as a subalgebra of the Jacobian algebra $\mathcal S=\mathbb K[[x_1,\ldots,x_n]]$, where $\mathbb K$ is the fraction field of the underlying commutative algebra. This realization induces an embedding of the derived central quotient into $\mathcal S/\mathbb K$.
		
		For a nonzero weighted Jacobian and Wronskian brackets defined by commuting derivations on a unital commutative domain, we show that the associated Poisson or generalized Poisson $n$-Lie algebra is simple precisely when the weight is invertible and the domain has no nonzero proper ideal invariant under all the defining derivations. A simplicity criterion is obtained for Pozhidaev's monomial algebras. The resulting simple algebras, the $(n+1)$-dimensional vector product algebra $O^n$, and the Cantarini--Kac algebras of types $W$ and $SW$ all admit explicit embeddings into algebras of type~$S$. For each $m\geq1$, the Wronskian construction with $m$ fixed columns yields a family of simple $n$-Lie algebras. The corresponding Jacobian construction never yields a simple $n$-Lie algebra on the full coefficient algebra. Every embedding of a simple $n$-Lie algebra $\mathcal L$ into an algebra $\mathcal S$ of type~$S$ induces an embedding of $\mathcal L$ into the derived central quotient of $\mathcal S$. In view of the embeddings above, we conjecture that every infinite-dimensional simple $n$-Lie algebra over an algebraically closed field of characteristic zero embeds into the derived central quotient of a Cantarini--Kac algebra of type~$S$.
	\end{abstract}
	
	\section{Introduction}
	In Nambu mechanics, two Hamiltonians govern the evolution of an observable through a ternary Jacobian bracket rather than the usual binary Poisson bracket~\cite{Nambu}. Takhtajan~\cite{Takhtajan1} formulated the corresponding axioms for brackets with $n$ arguments. In a Poisson $n$-Lie algebra, also called a Nambu--Poisson algebra, fixing $n-1$ arguments of the bracket yields a linear operator. By the Leibniz rule, this operator is a derivation of the commutative associative product, and by the fundamental identity, it is also a derivation of the bracket. For $n\geq3$, Nambu--Poisson tensors on a manifold are decomposable at each point~\cite{AlekseevskyGuha,Gautheron}. Hietarinta~\cite{Hietarinta} showed that, near each regular point, the bracket can be written as a weighted Jacobian determined by $n$ commuting vector fields.
	
	In a generalized Poisson $n$-Lie algebra, the bracket satisfies the fundamental identity and has a differential order of at most one in each argument. On a unital algebra, evaluating the bracket with one argument equal to the unit determines the correction term in the Leibniz rule. Consequently, the ordinary Leibniz rule holds exactly when the unit is central for the bracket. For the algebra $C^\infty(M)$ of smooth functions on a manifold $M$, the generalized Poisson $n$-Lie brackets are precisely the Nambu--Jacobi brackets~\cite{GrabowskiMarmo,MarmoVilasiVinogradov}. The Jacobian and Wronskian determinants illustrate the role of the unit. In the Jacobian determinant, every row consists of derivatives, so inserting the unit produces a zero column. In the Wronskian determinant, the first row consists of the functions themselves, so setting the first argument equal to the unit yields the Jacobian determinant of the remaining functions. Both brackets occur in the classification of Cantarini and Kac~\cite{CKPoisson}. For $n\geq3$, over an algebraically closed field of characteristic zero, every simple linearly compact Nambu--Poisson algebra is isomorphic to the formal Jacobian algebra. In the generalized case, every such algebra is isomorphic to either the formal Jacobian algebra or the formal Wronskian algebra after a change of bracket by an invertible element.

	Filippov~\cite{Filippov} introduced $n$-Lie algebras as vector spaces equipped with a skew-symmetric $n$-linear bracket satisfying the fundamental identity. Kasymov~\cite{Kasymov} developed their representation theory and proved an analogue of Engel's theorem. The role of simple algebras in the finite-dimensional theory is made precise by Ling's Levi decomposition~\cite{Ling}. In characteristic zero, the solvable radical has a semisimple complement, which is a direct sum of simple $n$-Lie algebras. For $n\geq3$, Ling~\cite{Ling} proved that every finite-dimensional simple $n$-Lie algebra over an algebraically closed field of characteristic zero is isomorphic to Filippov's $(n+1)$-dimensional vector product algebra $O^n$.
	
	For $n\geq3$, Cantarini and Kac~\cite{CantariniKac} proved that every infinite-dimensional simple linearly compact $n$-Lie algebra over an algebraically closed field of characteristic zero is isomorphic to one of the three algebras $S^n$, $W^n$, and $SW^n$. In Appendix~A of the same paper, they describe three more general constructions, $S(\mathcal A,\mathfrak g)$, $W(\mathcal A,\mathfrak g)$, and $SW(\mathcal A,D)$, in which both the coefficient algebra and its derivations may vary. They asked whether further isomorphism types of infinite-dimensional simple $n$-Lie algebras occur when linear compactness is no longer assumed. Other examples include Filippov's algebras of Jacobians~\cite{FilippovJacobian} and Pozhidaev's monomial $n$-Lie algebras and simple quotients of Jacobian algebras~\cite{PozhidaevMonomial,PozhidaevQuotients,PozhidaevCentral}. For $n=3$, further examples have been constructed on Laurent polynomial algebras and realized using canonical Nambu brackets~\cite{BaiLiWang,BaiWu}.
	
	Earlier work~\cite{COT} compared Pozhidaev's two families of simple $n$-Lie algebras, $P(H,t)$ and $E(H)$~\cite{PozhidaevQuotients,PozhidaevCentral}, with the Cantarini--Kac constructions. They realized $E(H)$ as an algebra of type~$W$. For every additive subgroup $H\subseteq\mathbb C^n$ spanning $\mathbb C^n$ and every $0\ne t\in H$, they used invariants of the bracket to distinguish $P(H,t)$ from every simple algebra defined on the  underlying space of a construction of type $S$, $W$, or $SW$. They also constructed a Jacobian algebra $\mathcal S$ of type~$S$ on the group algebra $\mathbb C[H]$ such that $P(H,t)\cong\mathcal S'/\mathbb C1$. Thus, a derived central quotient of an algebra of type~$S$ can yield a simple $n$-Lie algebra that is not isomorphic to any algebra obtained directly from the $S$, $W$, or $SW$ constructions.
	
	A result in \cite{Mashurov} gives a second reason to consider this quotient. The simplicity of a Poisson $n$-Lie algebra is defined in terms of ideals for both the associative product and the $n$-Lie bracket. Even when the Poisson algebra is simple, its unit spans a central ideal for the underlying bracket. It is proved that if $\mathcal L$ is the $n$-Lie algebra underlying a unital simple Poisson $n$-Lie algebra in characteristic zero, then $\mathcal L'/(\mathcal L'\cap Z(\mathcal L))$ is simple. Here, $\mathcal L'$ is the span of all bracket values and $Z(\mathcal L)$ is the center of $\mathcal L$.
	
	Our aim is to construct further examples of infinite-dimensional simple $n$-Lie algebras and to describe their embeddings into Jacobian algebras of type~$S$ or their derived central quotients. We prove a simplicity criterion for Pozhidaev's monomial algebras with decomposable coefficients and construct a type~$S$ embedding for each simple algebra of this family. As an application, for every $m\geq1$ we obtain a family of simple $n$-Lie algebras on Laurent polynomials by adjoining $m$ fixed columns to a Wronskian determinant. We also construct explicit embeddings of the finite-dimensional vector product algebra $O^n$ and the Cantarini--Kac algebras of types $W$ and $SW$ into algebras of type~$S$. We prove that the derived central quotient of every unital simple generalized Poisson $n$-Lie algebra $\mathcal{GP}$ is simple, extending Mashurov's theorem~\cite{Mashurov}. We also embed the underlying $n$-Lie algebra of $\mathcal{GP}$ into a formal Jacobian algebra over the fraction field of its coefficient algebra, with an induced embedding of the derived central quotient.
	
	The simple monomial and fixed-column algebras considered here, as well as the simple algebras of types $W$ and $SW$, all embed into the derived central quotients of algebras of type~$S$. Together with the realization of $P(H,t)$ as such a quotient~\cite{COT}, our embedding theorems suggest the following conjecture.
	
	\medskip
	\noindent\textbf{Conjecture.}
	\emph{Let $n\geq3$ and let $\mathbb F$ be an algebraically closed field of characteristic zero. For every infinite-dimensional simple $n$-Lie algebra $\mathcal L$ over $\mathbb F$, there exists a Cantarini--Kac algebra $\mathcal S$ of type~$S$ over $\mathbb F$ such that $\mathcal L$ admits an $\mathbb F$-linear embedding of $n$-Lie algebras into $\mathcal S'/(\mathcal S'\cap Z(\mathcal S))$.}
	\medskip
	
	The paper is organized as follows. Section~\ref{sec2} recalls the basic definitions and constructions of Cantarini and Kac. Section~3 considers the nonzero weighted Jacobian and Wronskian brackets on a unital domain with commuting derivations. In each case, the simplicity of the associated Poisson or generalized Poisson algebra is equivalent to the invertibility of the weight and the absence of nonzero proper ideals stable under all the defining derivations.  For Wronskian brackets, the same criterion characterizes the simplicity of the underlying $n$-Lie algebra. Section~\ref{sec4} treats simplicity and embeddings for Pozhidaev's monomial construction with decomposable coefficients. Section~5 embeds the constructions of types $W$ and $SW$ into algebras of type~$S$. Section~6 determines when a Wronskian bracket with fixed columns satisfies the fundamental identity, constructs simple examples for every number of fixed columns, and proves that the corresponding Jacobian construction never yields a simple $n$-Lie algebra on the full coefficient algebra when at least one column is fixed. Section~\ref{sec7} proves the simplicity of the derived central quotient in the generalized Poisson case. Section~8 constructs the formal Jacobian realization and deduces the embedding of derived central quotients.
	
	Throughout the paper, $n\geq3$ and  the ground field $\mathbb{F}$ is algebraically closed of characteristic zero. All vector spaces and algebras are over $\mathbb{F}$ unless another field is specified. Associative algebras are commutative, and an identity element is required only when stated.
	
	\section{Preliminaries}\label{sec2}
	
	In this section, we recall the definitions of $n$-Lie algebras and (generalized) Poisson $n$-Lie algebras, together with the corresponding notions of simplicity. We then fix the notation for $\delta$-derivations, inner derivations, and centroids, and recall the constructions of types $S$, $W$, and $SW$ from \cite{CantariniKac}. For further background on $n$-Lie algebras and related $n$-ary structures, we refer to \cite{CKPoisson,Az,Dzhum,Filippov}.
	
	\begin{definition}
		An \emph{$n$-Lie algebra} is a vector space $\mathcal{L}$ endowed with a skew-symmetric $n$-linear bracket satisfying the \emph{fundamental identity}
		\begin{equation}\label{eq2.1}
			\big[x_1,\ldots,x_{n-1},[y_1,\ldots,y_n]\big]=\sum\limits_{j=1}^n\big[y_1,\ldots,[x_1,\ldots,x_{n-1},y_j],\ldots,y_n\big].
		\end{equation}
		A subspace $\mathcal{I}\subseteq \mathcal{L}$ is an \emph{ideal} if $[\mathcal{I},\mathcal{L},\ldots,\mathcal{L}]\subseteq \mathcal{I}$. The algebra $\mathcal{L}$ is \emph{simple} if its bracket is nonzero and its only ideals are $0$ and $\mathcal{L}$.
	\end{definition}
	
	An \emph{isomorphism} of $n$-Lie algebras is a linear bijection preserving the bracket.
	Let $\mathcal I$ be an ideal of an $n$-Lie algebra $\mathcal L$. The \emph{derived series} of $\mathcal I$ is defined by 
	\begin{equation}\label{eq2.2} \mathcal I^{(1)}=\mathcal I,\qquad \mathcal I^{(k+1)}=[\mathcal I^{(k)},\ldots,\mathcal I^{(k)}],\quad k\geq1.
	\end{equation}
	We write $\mathcal L'=\mathcal L^{(2)}$ for the derived algebra of $\mathcal L$.
	
	\begin{definition} A \emph{Poisson $n$-Lie algebra} is an associative algebra $(\mathcal{A}, \cdot)$ equipped with an $n$-Lie bracket $[-, \dots, -]$ satisfying
		\begin{equation}\label{eq2.3}
			[a \cdot b,f_2,\ldots,f_n]=a \cdot [b,f_2,\ldots,f_n]+b \cdot [a,f_2,\ldots,f_n].
		\end{equation}
		A \emph{generalized Poisson $n$-Lie algebra} is a unital associative algebra $\mathcal{A}$ with an $n$-Lie bracket satisfying
		\begin{equation}\label{eq2.4}
			[a \cdot b,f_2,\ldots,f_n]
			=a \cdot [b,f_2,\ldots,f_n]
			+b \cdot [a,f_2,\ldots,f_n]
			-ab \cdot [1,f_2,\ldots,f_n].
		\end{equation}
		Thus a generalized Poisson $n$-Lie algebra is Poisson precisely when $[1,\mathcal{A},\ldots,\mathcal{A}]=0$.
	\end{definition}
	
	For a Poisson $n$-Lie algebra $\mathcal{P}$ and a generalized Poisson $n$-Lie algebra $\mathcal{GP}$, we use the notation 
	$$\mathcal{P}_{\mathcal{A}}=(\mathcal{P},\cdot), \qquad \mathcal{P}_{\mathcal{L}}=(\mathcal{P},[-,\ldots,-]), \qquad \mathcal{GP}_{\mathcal{A}}=(\mathcal{GP},\cdot),\qquad \mathcal{GP}_{\mathcal{L}}=(\mathcal{GP},[-,\ldots,-]),$$
	where the subscripts ${\mathcal{A}}$ and ${\mathcal{L}}$ indicate the underlying commutative associative and $n$-Lie algebra structures, respectively.
	
	An associative ideal $\mathcal{I}$ of a (generalized) Poisson $n$-Lie algebra $\mathcal{P}$ is called a (generalized) \emph{Poisson ideal} if $[\mathcal{I},\mathcal{P},\ldots,\mathcal{P}]\subseteq \mathcal{I}.$  A (generalized) Poisson $n$-Lie algebra $\mathcal A$ is called \emph{simple} if its $n$-Lie bracket is not identically zero and it has no nonzero proper (generalized) Poisson ideals.
	
	Let $\mathcal{D}\subseteq\Der(\mathcal{A})$ and assume $\mathcal{A}^2\ne0$. An associative ideal $\mathcal{I}$ is a \emph{$\mathcal D$-ideal} if $D(\mathcal{I})\subseteq \mathcal{I}$ for every $D\in\mathcal D$. We call $\mathcal{A}$ \emph{$\mathcal D$-simple} if its only $\mathcal D$-ideals are $0$ and $\mathcal{A}$.
	
	\begin{theorem} \cite{Posner}\label{thm2.3}
		Let $\mathcal{A}$ be a commutative associative algebra over a field of characteristic zero  with $\mathcal{A}^2\ne0$. If $\mathcal{A}$ is $\mathcal D$-simple for some family $\mathcal D$ of derivations of $\mathcal{A}$, then $\mathcal{A}$ has no zero divisors.
	\end{theorem}
	
	Let $\mathcal{L}$ be an $n$-Lie algebra over a field $\mathbb{F}$ and fix $\delta\in \mathbb{F}$. Following \cite{FilippovDelta} we define $\delta$-derivations for an $n$-Lie algebra $\mathcal{L}$. An $\mathbb{F}$-linear map $T:\mathcal{L}\to \mathcal{L}$ is a \emph{$\delta$-derivation} if
	$$T([x_1,\ldots,x_n])=\delta\sum\limits_{j=1}^{n}[x_1,\ldots,T(x_j),\ldots,x_n]$$
	for all $x_1,\ldots,x_n\in \mathcal{L}$. We denote by $\operatorname{Der}_{\delta}(\mathcal{L})$ the space of all $\delta$-derivations of $\mathcal{L}$.
	Note that $[\operatorname{Der}_{\delta_1}(\mathcal{L}),\operatorname{Der}_{\delta_2}(\mathcal{L})]\subseteq \operatorname{Der}_{\delta_1\delta_2}(\mathcal{L})$ and, in particular, $\operatorname{Der}_{1}(\mathcal{L})$ forms a Lie algebra under commutators. The operator $\operatorname{ad}: \wedge^{n-1}\mathcal{L} \to \operatorname{End}(\mathcal{L})$ defined by $\operatorname{ad}(x_1,\ldots,x_{n-1})(y)=[x_1,\ldots,x_{n-1},y]$ is said to be the \emph{elementary inner derivations}. The span of elementary inner derivations forms the ideal (denoted by $\Inder(\mathcal{L})$) of ${\Der}_1(\mathcal{L})$.
	
	The \emph{centroid} of $\mathcal{L}$ is $\Cent(\mathcal{L})=\left\{T\in\End(\mathcal{L})\mid [T,\Inder(\mathcal{L})]=0\right\}.$ Note that 
	$\Cent(\mathcal{L})\subseteq\mathcal {\Der}_{\frac{1}{n}}(\mathcal{L})$.
	
	A simple $n$-Lie algebra over a field $\mathbb{F}$ is \emph{central simple} if $\Cent(\mathcal{L})=\mathbb{F} \id$. 
	Further we shall use the following space related to $\mathcal{L}$: 
	$$\mathcal M(\mathcal{L})=\left\{m\in\operatorname{Hom}(S^2 \mathcal{L},\mathcal{L})\mid T\circ m=m\circ\bigl(T\otimes\operatorname{id}_\mathcal{L}+\operatorname{id}_{\mathcal{L}}\otimes T\bigr), \forall\,T\in\Inder(\mathcal{L})\right\}.$$
	
	An element $T\in \operatorname{End}(\mathcal{L})$ is called \emph{nilpotent} if $T^k=0$ for some $k\geq1$. It is \emph{locally nilpotent} if, for every $v$, there exists some $k$ such that $T^k(v)=0$, and \emph{locally finite} if $\Span\{T^jv:j\geq0\}$ is finite-dimensional for every $v$.
	
	For a unital associative algebra $\mathcal{A}$ with identity $1_{\mathcal{A}}$, we denote its group of invertible elements by
	$$\mathcal{A}^{\times}=\{a\in\mathcal{A}\mid ab=ba=1_{\mathcal{A}}\text{ for some } b\in\mathcal{A}\}.$$
	
	Following~\cite{CantariniKac}, we denote by $O^n$ the $(n+1)$-dimensional simple vector product $n$-Lie algebra. We choose a basis $\{e_1,\ldots,e_{n+1}\}$ in which the bracket is given by
	$$[e_1,\ldots,\widehat{e_i},\ldots,e_{n+1}]=(-1)^{n+1-i}e_i,\qquad 1\leq i\leq n+1.$$
	
	We recall the determinant formulas from \cite{CantariniKac} and specify the underlying vector spaces. Let $\mathcal{A}$ be a commutative associative algebra, and let $\mathfrak{g}\subseteq\Der \mathcal{A}$ be a Lie algebra. 
	Assume that $\mathcal{A}$ is $\mathfrak{g}$-simple. If $\dim\mathfrak{g}=n$ and $D_1,\ldots,D_n$ form a basis of $\mathfrak{g}$, then $S(\mathcal{A},\mathfrak{g})$ is the vector space $\mathcal{A}$ with bracket
	$$ [f_1,\ldots,f_n]_{\mathrm J}
	=\det\!\begin{pmatrix}
		D_1(f_1)&\cdots&D_1(f_n)\\
		\vdots&&\vdots\\
		D_n(f_1)&\cdots&D_n(f_n)
	\end{pmatrix}.$$
	
	If $\dim\mathfrak{g}=n-1$ and $D_1,\ldots,D_{n-1}$ form a basis of $\mathfrak{g}$, then $W(\mathcal{A},\mathfrak{g})$ is again the vector space $\mathcal{A}$, now with bracket
	$$[f_1,\ldots,f_n]_{\mathrm W} =\det\!\begin{pmatrix}
		f_1&\cdots&f_n\\
		D_1(f_1)&\cdots&D_1(f_n)\\
		\vdots&&\vdots\\
		D_{n-1}(f_1)&\cdots&D_{n-1}(f_n)
	\end{pmatrix}.$$
	
	For the third construction, take $\mathfrak g=\mathbb F D$ and assume that $\mathcal A$ has no nonzero proper $D$-invariant ideals. Let
	$$SW(\mathcal A,D)=\mathcal A^{\langle1\rangle}\oplus\cdots\oplus\mathcal A^{\langle n-1\rangle}$$
	be the direct sum of $n-1$ copies of $\mathcal A$. For $h\in\mathcal A$,
	denote by $h^{\langle k\rangle}$ the corresponding element of
	$\mathcal A^{\langle k\rangle}$. Then
	$$[f_1^{\langle j_1\rangle},\ldots,f_n^{\langle j_n\rangle}]_{\mathrm{SW}}=0\qquad\text{unless }\{j_1,\ldots,j_n\}=\{1,\ldots,n-1\},$$
	\begin{align*}
		&[f_1^{\langle1\rangle},\ldots,f_{k-1}^{\langle k-1\rangle},f_k^{\langle k\rangle},f_{k+1}^{\langle k\rangle},f_{k+2}^{\langle k+1\rangle},\ldots,f_n^{\langle n-1\rangle}]_{\mathrm{SW}}\\
		&\quad=(-1)^{k+n-1}\bigl(f_1\cdots f_{k-1}(D(f_k)f_{k+1}-f_kD(f_{k+1}))  f_{k+2}\cdots f_n\bigr)^{\langle k\rangle}.
	\end{align*}
	
	\section{Simplicity criteria and type~$S$ embeddings for weighted Jacobian and Wronskian brackets}
	
	Let $\mathcal A$ be a unital commutative domain over a field $\mathbb F$ of characteristic zero, and let $\mathcal D=\{D_1,\ldots,D_r\}$ be a family of commuting derivations of $\mathcal A$. The weighted Jacobian and Wronskian brackets on $\mathcal A$ give rise to Poisson and generalized Poisson $n$-Lie algebras, respectively. For either nonzero bracket, the resulting algebra is simple precisely when $\mathcal A$ is $\mathcal D$-simple and the weight is a unit. We also give type~$S$ realizations for both constructions.
	
	For the Jacobian bracket, take $r=n$ and set
	$$[f_1,\ldots,f_n]_h=h[f_1,\ldots,f_n]_{\mathrm J}=h\det\bigl(D_i(f_j)\bigr)_{i,j=1}^n,\qquad 0\ne h\in\mathcal A.$$
	
	\begin{theorem}\label{thm3.1}
		The algebra $\mathcal{P}(h):=(\mathcal{A},\cdot,[-,\ldots,-]_h)$ is a Poisson $n$-Lie algebra and is simple if and only if $h\in\mathcal{A}^{\times}$ and $\mathcal{A}$ is $\mathcal D$-simple.
	\end{theorem}
	
	\begin{proof}
		Fix $x_1,\ldots,x_n\in\mathcal A$, and let $a_i$ denote the $(i,n)$-cofactor of the matrix $(D_i(x_j))_{i,j=1}^n$. The inner derivations of the formal Jacobian $n$-Lie algebra are precisely the divergence-free formal vector fields~\cite{CantariniKac}. In particular, Jacobian inner derivations have zero divergence. Thus, $\sum\limits_{i=1}^n D_i(a_i)=0$.
		
		Set $H=h\sum\limits_{k=1}^n a_kD_k$. For $f_1,\ldots,f_n\in\mathcal A$, write $J=[f_1,\ldots,f_n]_{\mathrm J}$ and let $C_{ij}$ be the cofactor of $(D_i(f_j))_{i,j=1}^n$. Applying the derivation $H$ to the determinant gives $H(J)=\sum\limits_{i,j=1}^n C_{ij}H(D_i(f_j)).$ Since $[D_i,H]=\sum\limits_{k=1}^n D_i(ha_k)D_k$, the difference between the two sides of \eqref{eq2.1} is
		\begin{align*}
			&H(hJ)-h\sum\limits_{j=1}^n[f_1,\ldots,H(f_j),\ldots,f_n]_{\mathrm J}\\
			&\qquad=H(h)J+h\sum\limits_{i,j=1}^n C_{ij}\bigl(H(D_i(f_j))-D_i(H(f_j))\bigr)\\
			&\qquad=H(h)J-h\sum\limits_{i,k=1}^n D_i(ha_k)\sum\limits_{j=1}^n C_{ij}D_k(f_j).
		\end{align*}
		Replacing row $i$ by row $k$ and expanding along row $i$ gives $\sum\limits_{j=1}^n C_{ij}D_k(f_j)=\delta_{ik}J$. If $k\ne i$, the resulting matrix has two equal rows, if $k=i$, its determinant is $[f_1,\ldots,f_n]_{\mathrm J}$.
		
		Consequently, the difference reduces to $\left(H(h)-h\sum\limits_{i=1}^n D_i(ha_i)\right)[f_1,\ldots,f_n]_{\mathrm J}.$ Since 
		$$H(h)=h\sum\limits_{i=1}^n a_iD_i(h) \quad \mbox{and} \quad D_i(ha_i)=a_iD_i(h)+hD_i(a_i),$$
		this expression equals $-h^2\left(\sum\limits_{i=1}^n D_i(a_i)\right)[f_1,\ldots,f_n]_{\mathrm J}=0.$ This proves the fundamental identity.
		
		The product rule for $D_i$, together with the linearity of the determinant in its first column, yields the Leibniz rule for $h[-,\ldots,-]_{\mathrm J}$. Because all values of this bracket lie in $h\mathcal A$, the latter is a nonzero Poisson ideal. Moreover, expanding along a column corresponding to an element of a $\mathcal D$-ideal shows that every $\mathcal D$-ideal is a Poisson ideal. Consequently, if $\mathcal P(h)$ is a simple Poisson $n$-Lie algebra, then $h\mathcal A=\mathcal A$, so that $h$ is invertible, and $\mathcal A$ is $\mathcal D$-simple.
		
		Conversely, suppose that $h\in \mathcal{A}^{\times}$ and $\mathcal A$ is $\mathcal D$-simple. Consider the associative ideal $\mathcal A[\mathcal A,\ldots,\mathcal A]_{\mathrm J}$. One can check that this ideal is $\mathcal D$-stable and, being nonzero, equals $\mathcal A$. Since $h$ is invertible, we have $h\mathcal A[\mathcal A,\ldots,\mathcal A]_{\mathrm J}=\mathcal A.$
		
		For any $f\in\mathcal A$, expansion along the $j$th column gives
		$$[f_1,\ldots,f_{j-1},f,f_{j+1},\ldots,f_n]_{\mathrm J} = \sum\limits_{i=1}^n C_{ij}D_i(f).$$
		Expanding along the  $f$ column gives $\sum\limits_{j=1}^n D_k(f_j)C_{ij}=\delta_{ik}[f_1,\ldots,f_n]_{\mathrm J}.$ Consequently, we obtain
		\begin{equation}
			\begin{aligned}\label{eq3.1}
				\sum\limits_{j=1}^n hD_k(f_j)[f_1,\ldots,f_{j-1},f,f_{j+1},\ldots,f_n]_{\mathrm J}
				&=h\sum\limits_{i=1}^n D_i(f)\left(\sum\limits_{j=1}^n D_k(f_j)C_{ij}\right)\\
				&=h[f_1,\ldots,f_n]_{\mathrm J}\,D_k(f).
			\end{aligned}
		\end{equation}

		Let $\mathcal I$ be a Poisson ideal and $f\in\mathcal I$. Every weighted bracket on the left-hand side of \eqref{eq3.1} has an argument in $\mathcal I$, so $h[f_1,\ldots,f_n]_{\mathrm J} D_k(f)\in\mathcal I$ for all $f_1,\ldots,f_n\in\mathcal A$. Since the weighted bracket values generate $\mathcal A$ as an associative ideal, we may express $1$ as a finite $\mathcal A$-linear combination of these values. Multiplying this expression by $D_k(f)$ shows that $D_k(f)\in\mathcal I$. Thus, $\mathcal I$ is $\mathcal D$-stable, and $\mathcal D$-simplicity implies that $\mathcal I=0$ or $\mathcal I=\mathcal A$. Thus, $\mathcal P(h)$ is a simple Poisson $n$-Lie algebra.
	\end{proof}
	
	For a Poisson or generalized Poisson $n$-Lie algebra, $Z(-)$ denotes the center of the underlying $n$-Lie algebra. We also write $\mathcal{P}'=[\mathcal{P},\ldots,\mathcal{P}]$ for the derived algebra of $\mathcal{P}_{\mathcal{L}}$.
	
	\begin{corollary}
		We have $Z\big(\mathcal{P}(h)\big)=\bigcap\limits_{i=1}^n\operatorname{Ker} D_i.$ If $\mathcal{P}(h)$ is a simple Poisson $n$-Lie algebra, then the quotient $\mathcal{P}(h)'\big/\Big(\mathcal{P}(h)'\cap Z\big(\mathcal{P}(h)\big)\Big)$ is a simple $n$-Lie algebra.
	\end{corollary}
	
	\begin{proof} Let $z\in Z\big(\mathcal{P}(h)\big)$. The LHS of equation  \eqref{eq3.1} vanishes for $f=z$. Choose a tuple with $h[f_1,\ldots,f_n]_{\mathrm J}\ne0$. Since $\mathcal{A}$ is a domain, we obtain $D_k(z)=0$ for every $k$. Conversely, if $z\in\bigcap\limits_{i=1}^n\operatorname{Ker} D_i$, then every Jacobian determinant having $z$ as an argument contains a zero column, so $z$ is central. The simplicity of the quotient as an $n$-Lie algebra follows from \cite{Mashurov}.
	\end{proof}
	
	Next, we show that this quotient embeds into the derived central quotient of a Cantarini--Kac algebra of type~$S$. Let $\mathbb K$ be the field of fractions of $\mathcal A$.
	
	\begin{proposition}\label{prop3.3} There is an embedding of $n$-Lie algebras
		\begin{equation}\label{eq3.2}
			\frac{\mathcal P(h)'}{\mathcal P(h)'\cap Z(\mathcal P(h))} \hookrightarrow \frac{\mathcal S'}{\mathcal S'\cap Z(\mathcal S)}
		\end{equation}
		for some Cantarini--Kac algebra  of type $S$. If $\mathcal P(h)$ is a simple Poisson $n$-Lie algebra, then the image of this embedding is a simple $n$-Lie subalgebra.
	\end{proposition}
	\begin{proof} Set $R=\mathbb K[[t_1,\ldots,t_n]]$ and consider the  map
		$$\tau:\mathcal A\longrightarrow R,\qquad\tau(a)=\sum_{\alpha\in\mathbb Z_{+}^{n}}\frac{D^\alpha(a)}{\alpha!}t^\alpha,$$
		where $D^\alpha=D_1^{\alpha_1}\cdots D_n^{\alpha_n}$ and $\alpha!=\alpha_1!\cdots\alpha_n!$. Commutativity of the derivations $D_1,\ldots,D_n$ gives 
		$$\tau(ab)=\tau(a)\tau(b),\qquad \partial_{t_i}\tau(a)=\tau(D_i(a)),\quad 1\leq i\leq n.$$
		Moreover, $\tau(a)(0)=a$, so $\tau$ is an injective algebra homomorphism. Writing $H=\tau(h)$, then we have $\tau([a_1,\ldots,a_n]_h)=H\det\bigl(\partial_{t_i}\tau(a_j)\bigr)_{i,j=1}^{n}.$ Since $H(0)=h\ne0$, $H$ is invertible. Write $H^{-1}=\sum\limits_{r\geq0}H_r(t_2,\ldots,t_n)t_1^r$ and define $Y=(Y_1,\ldots,Y_n)$ by
		$$ Y_1(t)=\sum_{r\geq0}\frac{H_r(t_2,\ldots,t_n)}{r+1}t_1^{r+1},\qquad Y_i(t)=t_i,\quad 2\leq i\leq n.$$
		Then $Y(0)=0$, and the linear term of $Y$ is $\operatorname{diag}(h^{-1},1,\ldots,1)$. Set $B=\mathbb K[[y_1,\ldots,y_n]]$ and let $\sigma\colon B\to R$ be the substitution map $F\mapsto F(Y_1(t),\ldots,Y_n(t))$. Since the linear term of $Y$ is invertible, $\sigma$ is an isomorphism. By construction, we have  $$\det\bigl(\partial_{t_i}Y_j\bigr)_{i,j=1}^{n}=H^{-1}.$$
		Consequently, the chain rule gives, for all $F_1,\ldots,F_n\in B$,
		\begin{align*}
			H\det\bigl(\partial_{t_i}\sigma(F_j)\bigr)_{i,j=1}^{n}
			&=H\det\bigl(\partial_{t_i}Y_j\bigr)_{i,j=1}^{n}\det\bigl(\sigma(\partial_{y_i}F_j)\bigr)_{i,j=1}^{n}\\
			&=\sigma\left(\det\bigl(\partial_{y_i}F_j\bigr)_{i,j=1}^{n}\right).
		\end{align*}
		Thus the injective algebra homomorphism $\varphi=\sigma^{-1}\circ\tau:\mathcal A\rightarrow B$ satisfies $\varphi([a_1,\ldots,a_n]_h)=[\varphi(a_1),\ldots,\varphi(a_n)]_{\mathrm J},$  where $[-,\ldots,-]_{\mathrm J}$ denotes the standard Jacobian bracket on $B$. In particular, $\varphi$ is an embedding of $n$-Lie algebras.
		
		Let $\mathfrak g=\operatorname{Span}\{\partial_{y_1},\ldots,\partial_{y_n}\}$ and $\mathcal S=S(B,\mathfrak g).$ The derivations $\partial_{y_1},\ldots,\partial_{y_n}$ commute and are linearly independent over $B$. Moreover, every nonzero $\mathfrak g$-invariant associative ideal of $B$ contains a unit. Thus, $B$ is $\mathfrak g$-simple. For every $F\in B$, the Jacobian bracket satisfies $[y_1,\ldots,y_{i-1},F,y_{i+1},\ldots,y_n]_{\mathrm J}=\partial_{y_i}F.$ It follows that every central element has all its partial derivatives equal to zero and hence is constant. Conversely, every constant series is central. Therefore, $Z(\mathcal S)=\mathbb K1.$ Furthermore, given $F=\sum\limits_{r\geq0}F_r(y_2,\ldots,y_n)y_1^r\in B$, we set $G=\sum\limits_{r\geq0}\frac{F_r(y_2,\ldots,y_n)}{r+1}y_1^{r+1}.$ Then  $[G,y_2,\ldots,y_n]_{\mathrm J}=F,$ so $\mathcal S'=\mathcal S$.
		
		If $\mathcal P(h)'=0$, the required embedding is trivial. Otherwise, choose $b_1,\ldots,b_n\in\mathcal A$ such that $[b_1,\ldots,b_n]_h\ne0$, and put $F_j=\varphi(b_j)$. Since $\varphi$ is injective, the matrix  $J=\bigl(\partial_{y_i}F_j\bigr)_{i,j=1}^{n}$ has nonzero determinant. For $a\in Z(\mathcal P(h))$, replacing any column of $J$ by $\bigl(\partial_{y_1}\varphi(a),\ldots,\partial_{y_n}\varphi(a)\bigr)^{\mathsf T}$
		gives a matrix with zero determinant. Cramer's rule over $\operatorname{Frac}(B)$ therefore yields $\partial_{y_i}\varphi(a)=0$ for every $i$, and hence $\varphi(a)\in\mathbb K1$. Conversely, if $\varphi(a)\in\mathbb K1$, preservation of the bracket and injectivity of $\varphi$ imply that $a\in Z(\mathcal P(h))$. Thus, we obtain $\varphi^{-1}(\mathbb K1)=Z(\mathcal P(h)).$
		
		Let $\pi:\mathcal S\to\mathcal S/\mathbb K1$ be the canonical projection. Then, $\operatorname{Ker}\!\left((\pi\circ\varphi)\big|_{\mathcal P(h)'}\right) = \mathcal P(h)'\cap Z(\mathcal P(h)).$ Since $\mathcal S'=\mathcal S$ and $Z(\mathcal S)=\mathbb K1$, the restriction of $\pi\circ\varphi$ to $\mathcal P(h)'$ induces the embedding \eqref{eq3.2}.
		
		Finally, if $\mathcal P(h)$ is Poisson-simple, then \cite{Mashurov} implies that its derived central quotient is a simple $n$-Lie algebra. Therefore, its image under the above embedding is a simple $n$-Lie subalgebra.
	\end{proof}
	
	Let $\mathcal A$ and $\mathcal D$ be as above, with $r=n-1$. Fix $0\ne h\in\mathcal A$ and equip $\mathcal A$ with the nonzero weighted Wronskian bracket $h[-,\ldots,-]_{\mathrm W}$.  
	
	\begin{theorem}
		The dialgebra $\mathcal{GP}(h):=(\mathcal{A},\cdot,h[-,\ldots,-]_{\mathrm W})$ is a generalized Poisson $n$-Lie algebra. Moreover, the following conditions are equivalent:
		\begin{enumerate}
			\normalfont
			\renewcommand{\labelenumi}{\textup{(\roman{enumi})}}
			\item $h\in\mathcal{A}^{\times}$ and $\mathcal{A}$ is $\mathcal{D}$-simple.
			\item $\mathcal{GP}(h)$ is a simple generalized Poisson $n$-Lie algebra.
			\item The underlying $n$-Lie algebra $\mathcal{GP}(h)_{\mathcal L}$ is simple.
		\end{enumerate}
	\end{theorem}
	\begin{proof}
		Extend each $D_i$ to the algebra $\mathcal A[t,t^{-1}]$ by setting $D_i(t)=0$. This algebra is again a unital commutative domain. The extended derivations commute with one another and they commute with $\partial_t$. Consider the Jacobian bracket associated with $\partial_t,D_1,\ldots,D_{n-1}$. Factoring $t$ out of each of the last $n-1$ rows of its defining determinant gives
		\begin{equation}\label{eq3.3}
			ht^{2-n}[tf_1,\ldots,tf_n]_{\mathrm J}=th[f_1,\ldots,f_n]_{\mathrm W}.
		\end{equation}
		Since the weighted Wronskian bracket is nonzero, this identity shows that the weighted Jacobian bracket $ht^{2-n}[-,\ldots,-]_{\mathrm J}$ is also nonzero. Theorem~\ref{thm3.1} therefore applies and implies that this bracket satisfies the fundamental identity on $\mathcal A[t,t^{-1}]$.
		
		For $f_1,\ldots,f_{n-1},g_1,\ldots,g_n\in\mathcal A$, apply the fundamental identity for the weighted Jacobian bracket to $tf_1,\ldots,tf_{n-1}$ and $tg_1,\ldots,tg_n$.
		Using~\eqref{eq3.3} for both the inner and outer brackets gives
		\begin{align*}
			&t\,h\bigl[f_1,\ldots,f_{n-1},h[g_1,\ldots,g_n]_{\mathrm W}\bigr]_{\mathrm W}\\
			&\qquad=t\,h\sum\limits_{j=1}^{n}\bigl[g_1,\ldots,g_{j-1},h[f_1,\ldots,f_{n-1},g_j]_{\mathrm W},g_{j+1},\ldots,g_n\bigr]_{\mathrm W}.
		\end{align*}
		Cancelling $t$ gives the fundamental identity for the weighted Wronskian bracket on $\mathcal A$.
		Expanding the determinant along its first column we obtain
		$$h[fg,f_2,\ldots,f_n]_{\mathrm W}=f\bigl(h[g,f_2,\ldots,f_n]_{\mathrm W}\bigr)+g\bigl(h[f,f_2,\ldots,f_n]_{\mathrm W}\bigr)-
		fg\bigl(h[1,f_2,\ldots,f_n]_{\mathrm W}\bigr).$$
		This proves \eqref{eq2.4}.
		It is clear that \textup{(iii)} implies \textup{(ii)}.
		
		Assume \textup{(ii)}. The nonzero principal ideal $h\mathcal A$ contains all values of the weighted bracket and is therefore a generalized Poisson ideal. Hence, $h\mathcal A=\mathcal A$, which implies that $h\in\mathcal A^\times$.
		
		Let $\mathcal I$ be a $\mathcal D$-ideal. Since $\mathcal I$ is an associative ideal invariant under each $D_i$, expansion along the column corresponding to an element of $\mathcal I$ shows that 
		$h[\mathcal I,\mathcal A,\ldots,\mathcal A]_{\mathrm W}\subseteq\mathcal I.$ Thus, $\mathcal I$ is a generalized Poisson ideal, and \textup{(ii)} gives $\mathcal I=0$ or $\mathcal I=\mathcal A$. Consequently, $\mathcal A$ is $\mathcal D$-simple, proving \textup{(i)}.
		
		Assume \textup{(i)}. Since $D_i(1)=0$, expansion along the first column gives
		$$[1,f_1,\ldots,f_{n-1}]_{\mathrm W}=\det(D_i(f_j))_{i,j=1}^{n-1}.$$
		Consequently, expanding the Wronskian determinant along its first row yields
		$$[f_1,\ldots,f_n]_{\mathrm W}=\sum\limits_{j=1}^n (-1)^{1+j}f_j[1,f_1,\ldots,\widehat{f_j},\ldots,f_n]_{\mathrm W}.$$
		
		Since the Wronskian bracket is nonzero, at least one of these minors is nonzero. Hence, the associative ideal $\mathcal A[1,\mathcal A,\ldots,\mathcal A]_{\mathrm W}$ is nonzero. The commutativity of the $D_i$ ensures that this ideal is $\mathcal D$-stable, so it equals $\mathcal A$ by $\mathcal D$-simplicity. As $h$ is invertible, the values $h[1,f_1,\ldots,f_{n-1}]_{\mathrm W}$ also generate $\mathcal A$.
		
		Repeating the calculation in \eqref{eq3.1}, we obtain
		\begin{equation}\label{eq3.4}
			\sum\limits_{j=1}^{n-1} D_k(f_j)h[1,f_1,\ldots,f_{j-1},f,f_{j+1},\ldots,f_{n-1}]_{\mathrm W}=h[1,f_1,\ldots,f_{n-1}]_{\mathrm W}\,D_k(f).
		\end{equation}
		Let $\mathcal I$ be a generalized Poisson ideal and take $f\in\mathcal I$. Each term on the left-hand side of \eqref{eq3.4} belongs to $\mathcal I$, and hence $h[1,\mathcal A,\ldots,\mathcal A]_{\mathrm W}\,D_k(f)\subseteq\mathcal I$. The weighted bracket values generate the unit ideal, so $D_k(f)\in\mathcal I$. Thus, $\mathcal I$ is a $\mathcal D$-ideal, and $\mathcal D$-simplicity implies that
		$\mathcal I=0$ or $\mathcal I=\mathcal A$. This proves \textup{(ii)}.
		
		Finally, assume \textup{(ii)}, and let $C_{ij}$ denote the $(i,j)$-cofactor of the Wronskian matrix for $f_1,\ldots,f_n$. Replacing $f_j$ by $af_j$ changes only column $j$, so the cofactors used in the expansion along that column are still $C_{ij}$. Applying the product rule in the expansion along the $j$th column and summing over $j$, we obtain
		$$\sum\limits_{j=1}^n[f_1,\ldots,af_j,\ldots,f_n]_{\mathrm W}=na[f_1,\ldots,f_n]_{\mathrm W}+\sum\limits_{i=1}^{n-1}D_i(a)\left(\sum\limits_{j=1}^n f_jC_{i+1,j}\right).$$
		For each $i$, the minors defining $C_{i+1,j}$ omit row $i+1$. Therefore, the inner sum expands the determinant along row $i+1$ after that row is replaced by the first row $(f_1,\ldots,f_n)$. The determinant vanishes because rows $1$ and $i+1$ coincide. Hence, 
		$$\sum\limits_{j=1}^n[f_1,\ldots,af_j,\ldots,f_n]_{\mathrm W}=na[f_1,\ldots,f_n]_{\mathrm W}.$$
		Multiplying both sides by $h$ gives the transposed Poisson identity for the weighted bracket $h[-,\ldots,-]_{\mathrm W}$. By \cite{MashurovTP}, its underlying $n$-Lie algebra is simple. Thus, \textup{(ii)} implies \textup{(iii)}.
	\end{proof}
	For an associative algebra $\mathcal{A}$ and $a\in \mathcal{A}$, let $P_a$ denote the multiplication operator $P_a(b)=ab$.
	\begin{corollary}
		Suppose that $\mathcal{GP}(h)$ is a simple generalized Poisson $n$-Lie algebra. Then, 
		$$\Cent\big(\mathcal{GP}(h)_{\mathcal{L}}\big)=\{P_a \ | \  a\in\mathcal{A},\ D_i(a)=0\text{ for all }1\le i\le n-1\}.$$
	\end{corollary}
	\begin{proof}
		If $a\in\mathcal{A}$ satisfies $D_i(a)=0$ for all $1\le i\le n-1$, then $a$ can be factored out of any column of the Wronskian determinant. Thus, $P_a$ belongs to the centroid.
		
		Conversely, let $T$ lie in the centroid, and set $a=T(1)$. The centroid property gives
		$$h[1,a,\mathcal{A},\ldots,\mathcal{A}]_{\mathrm W}=T\bigl(h[1,1,\mathcal{A},\ldots,\mathcal{A}]_{\mathrm W}\bigr)=0.$$
		By alternation, the LHS of \eqref{eq3.4} therefore vanishes when $f=a$. Since $h[1,\mathcal{A},\ldots,\mathcal{A}]_{\mathrm W}$ generate $\mathcal{A}$ as an ideal, that identity implies $D_k(a)=0$ for every $1\le k\le n-1$.
		
		It follows that $T-P_a$ belongs to the centroid and annihilates $1$. Hence, $\operatorname{Ker}(T-P_a)$ is an $n$-Lie ideal containing $1$. By simplicity, $\operatorname{Ker}(T-P_a)=\mathcal{A}$, and therefore, $T=P_a$.
	\end{proof}
	
	We now give a Jacobian realization of $\mathcal{GP}(h)_{\mathcal L}$ for every nonzero weight $h\in\mathcal A$.
	
	\begin{proposition}
		For every $h$, the underlying $n$-Lie algebra of $\mathcal{GP}(h)$ embeds into a Cantarini--Kac algebra of type $S$.
	\end{proposition}
	\begin{proof}
		Set $B=\mathbb K[t,t^{-1}]$. Extend each $D_i$ to $\mathbb K$ by the quotient rule and then to $B$ by setting $D_i(t)=0$. The extended derivations commute. Since $h\in\mathbb K^\times$, we may define
		$$E_0=ht^{2-n}\partial_t,\qquad
		E_i=D_i+\lambda_i t\partial_t,\qquad
		\lambda_i=\frac{D_i(h)}{(n-1)h},\quad 1\leq i\leq n-1.$$
		By the quotient rule and the commutativity of the $D_i$, we obtain $D_i(\lambda_j)=D_j(\lambda_i).$ Consequently, $[E_i,E_j]=[E_i,E_0]=0$, i.e.,  $E_0,\ldots,E_{n-1}$ pairwise commute.
		
		We next show that $B$ has no nonzero proper associative ideal stable under derivations $E_0,\ldots,E_{n-1}$. Let $\mathcal I$ be a nonzero such ideal. Since $t\partial_t=h^{-1}t^{n-1}E_0$, the ideal is stable under $t\partial_t$. Choose a nonzero Laurent polynomial $\sum\limits_{k\in F}a_kt^k\in\mathcal I$, where $F\subseteq\mathbb Z$ is finite and each $a_k\ne0$. For any $k_0\in F$, the operator 
		$$\prod_{\substack{k\in F\\ k\ne k_0}}\frac{t\partial_t-k\operatorname{id}}{k_0-k}$$
		preserves $\mathcal I$ and sends this polynomial to $a_{k_0}t^{k_0}$. Since $a_{k_0}t^{k_0}$ is invertible in $B$, we obtain $\mathcal I=B$.
		
		For $f_1,\ldots,f_n\in\mathcal A$, we have $E_0(tf_j)=ht^{2-n}f_j$ and $E_i(tf_j)=t\bigl(D_i(f_j)+\lambda_i f_j\bigr)$ for $1\leq i\leq n-1.$ Factoring $ht^{2-n}$ from the first row and $t$ from each remaining row, and then subtracting $\lambda_i$ times the resulting first row from row $i+1$, we obtain
		\begin{equation}\label{eq3.5}
			\det\bigl(E_i(tf_j)\bigr)_{\substack{0\leq i\leq n-1\\1\leq j\leq n}}=th[f_1,\ldots,f_n]_{\mathrm W}.
		\end{equation}
		
		Since $B$ is a domain and the determinant is nonzero for a suitable tuple, the derivations $E_0,\ldots,E_{n-1}$ are linearly independent over $B$. Hence, $\mathfrak g=\operatorname{Span}_{\mathbb F}\{E_0,\ldots,E_{n-1}\}\subseteq\operatorname{Der}_{\mathbb F}(B)$ is an $n$-dimensional abelian Lie algebra. The ideal argument above shows that $B$ is $\mathfrak g$-simple.
		
		Equip $S(B,\mathfrak g)$ with the Jacobian bracket associated with the basis $\{E_0,\ldots,E_{n-1}\}$ of $\mathfrak g$. Identity~\eqref{eq3.5} shows that the map $\varphi:\mathcal{GP}(h)_{\mathcal L}\rightarrow S(B,\mathfrak g),$ $\varphi(f)=tf,$ preserves the $n$-Lie bracket. Since multiplication by $t$ is injective, $\varphi$ is an embedding with image $t\mathcal A$, which is a proper subalgebra because $1\notin t\mathcal A$.
	\end{proof}
	
	\section{Simplicity and embeddings for Pozhidaev's monomial construction}\label{sec4}
	
	Here, we characterize simplicity over $\mathbb C$ for Pozhidaev's monomial $n$-Lie algebras with decomposable coefficients~\cite{PozhidaevMonomial} and embed each simple algebra of this family into the derived central quotient of a Cantarini--Kac algebra of type~$S$.
	
	Consider a field extension $\mathbb{E}/\mathbb{C}$ and an additive abelian group $G$. A map $h:G\to\mathbb{E}$ is called \emph{weakly additive} if 
	$$h(a+b)=h(a)+h(b)-h(0),\qquad a,b\in G.$$
	Let $h=(h_1,\ldots,h_n) : G \to \mathbb{E}^n$ be a map such that each $h_i$ is weakly additive, and set
	$$q=h(0)^{\mathsf T},\qquad \ell(a)=\big(h(a)-h(0)\big)^{\mathsf T}.$$
	Then $\ell:G\to\mathbb{E}^n$ is additive. Fix $t\in G$ and equip the group algebra $\mathbb{E}[G]=\bigoplus\limits_{a\in G}\mathbb{E}u_a$ with the $\mathbb{E}$-multilinear bracket determined by
	\begin{equation}\label{eq4.1}
		[u_{a_1},\ldots,u_{a_n}]=f(a_1,\ldots,a_n)u_{a_1+\cdots+a_n+t},
	\end{equation}
	where $f(a_1,\ldots,a_n)=\det\bigl(h_i(a_j)\bigr)_{1\le i,j\le n}$.
	
	This is Pozhidaev's construction associated with a decomposable weakly multilinear coefficient map. By \cite{PozhidaevMonomial}, the bracket satisfies the fundamental identity. Conversely, every nonzero decomposable weakly multilinear coefficient map in that construction has this form. We denote the resulting $n$-Lie algebra by $\mathcal{L}=\mathcal{L}(\mathbb{E},G,\ell,q,t)$ and view it as a complex $n$-Lie algebra by restriction of scalars.
	
	\begin{theorem}\label{thm4.1}
		The complex $n$-Lie algebra $\mathcal{L}$ is simple if and only if
		$$\operatorname{Ker}(\ell)=\{0\},\qquad\operatorname{Span}_{\mathbb{E}}\big\{\ell(G)\cup\{q\}\big\}=\mathbb{E}^n,\qquad nq\notin\ell(G).$$
	\end{theorem}
	\begin{proof}
		Since $0\in G$, the vectors $\ell(a)+q$, $a\in G$, span $\operatorname{Span}_{\mathbb E}\{\ell(G)+\mathbb E q\}$. Thus the bracket \eqref{eq4.1} is nonzero if and only if this space equals $\mathbb E^n$.
		
		If $\mathcal L$ is simple, the spanning condition follows. If $\operatorname{Ker}(\ell)\ne\{0\}$, then $\ell$ factors through $G/\operatorname{Ker}(\ell)$, and the natural map
		$$\mathbb E[G]\longrightarrow\mathbb E[G/\operatorname{Ker}(\ell)],\qquad u_a\longmapsto u_{a+\operatorname{Ker}(\ell)},$$
		is a surjective $n$-Lie homomorphism for the induced bracket. Its kernel is a nonzero proper ideal, contradicting simplicity. Hence $\ell$ is injective. Suppose next that $nq=\ell(a_0)$ for some $a_0\in G$. A bracket of basis elements can have degree $t-a_0$ only if $a_1+\cdots+a_n=-a_0$, in which case
		$$\sum_{i=1}^n\bigl(\ell(a_i)+q\bigr)=-\ell(a_0)+nq=0.$$
		The corresponding determinant therefore vanishes. Consequently, the coefficient of $u_{t-a_0}$ in every bracket is zero, so the derived algebra is a proper ideal of $\mathcal L$. Since the bracket is nonzero, this again contradicts simplicity. This proves necessity.
		
		Conversely, assume that the three conditions hold. We set $\Gamma=\ell(G)\subseteq\mathbb E^n$ and $\tau=\ell(t)$. The bracket then takes the form
		$$[u_{a_1},\ldots,u_{a_n}]=\det(a_1+q,\ldots,a_n+q)u_{a_1+\cdots+a_n+\tau},\qquad a_1,\ldots,a_n\in\Gamma.$$
		Set $c=(n-1)q-\tau$ and $\mathcal V=\operatorname{Span}_{\mathbb E}\{\Gamma\}.$ The spanning condition gives $\mathcal V+\mathbb E q=\mathbb E^n$, and hence $\dim_{\mathbb E}(\mathcal V)\ge n-1\ge2$. Moreover, since $0\in\Gamma$ and $\tau\in\Gamma$, we get $\operatorname{Span}_{\mathbb E}\{\Gamma+c\}=\mathcal V+\mathbb E c=\mathcal V+\mathbb E q = \mathbb E^n.$
		
		For $s\in\Gamma$ and $\lambda\in(\mathbb E^n)^*$, define the $\mathbb E$-linear operator $X_{s,\lambda}$ by 
		$$X_{s,\lambda}(zu_a)=z\lambda(a+q)u_{a+s},\qquad z\in\mathbb E,\quad a\in\Gamma.$$
		Assume that $s+c\ne0$ and $\lambda(s+c)=0$. Given $a_2,\ldots,a_{n-1}\in\Gamma$, set $a_n=s-\ell(t)-\sum\limits_{i=2}^{n-1}a_i$. The bracket formula yields
		$$[u_{a_2},\ldots,u_{a_n},zu_a]=z\det(a_2+q,\ldots,a_{n-1}+q,s+c,a+q)\,u_{a+s}.$$
		Since $\Gamma+q$ spans $\mathbb E^n$ and $s+c\ne0$, the determinant functionals in the last argument span the annihilator of $s+c$ as $a_2,\ldots,a_{n-1}$ range over $\Gamma$. Consequently, $X_{s,\lambda}$ is an $\mathbb E$-linear combination of inner derivations. The space of complex inner derivations is closed under multiplication by elements of $\mathbb E$, since $z\,\operatorname{ad}(x_2,\ldots,x_n)= \operatorname{ad}(zx_2,x_3,\ldots,x_n),$ $z\in\mathbb E.$ Thus, we conclude that $X_{s,\lambda}$ is inner.
		
		Conversely, expanding inner derivations in the $\mathbb E$-basis $\{u_a:a\in\Gamma\}$ shows that every homogeneous inner derivation of degree $s$ is an $\mathbb E$-linear combination of the operators given above. These operators vanish when $s+c=0$, and their defining functionals annihilate $s+c$. Since $\Gamma+q$ spans $\mathbb E^n$, the operator $X_{s,\lambda}$ uniquely determines $\lambda$. Hence, every nonzero inner derivation of the form $X_{s,\lambda}$ satisfies $s+c\ne0$ and $\lambda(s+c)=0$.
		
		Let $\mathcal I$ be a nonzero complex ideal of $\mathcal L$. Choose $0\ne F=\sum\limits_{i=1}^m z_i u_{a_i}\in\mathcal I$ with $m$ minimal, where the $a_i\in\Gamma$ are distinct and $0\ne z_i\in\mathbb E$. The condition $nq\notin\Gamma$ implies that $a+q\ne0$ for every $a\in\Gamma$. Suppose that two of the vectors $a_i+q$ are linearly independent. After relabeling, we may assume that these are $a_1+q$ and $a_2+q$. Since $\Gamma+c$ spans $\mathbb E^n$ and $n\ge3$, there exists $s\in\Gamma$ such that $s+c\notin\mathbb E(a_1+q)+\mathbb E(a_2+q).$ We may therefore choose $\lambda\in(\mathbb E^n)^*$ satisfying
		$$\lambda(s+c)=\lambda(a_1+q)=0 \quad \mbox{and} \quad \lambda(a_2+q)=1.$$
		The above criterion shows that $X_{s,\lambda}$ is inner. Hence $X_{s,\lambda}F$ is a nonzero element of $\mathcal I$ with less than $m$ terms, contradicting minimality. Thus, we obtain that the vectors $a_i+q$ span a one-dimensional subspace.
		
		Suppose now that $m>1$, and write $a_i+q=\alpha_i v$ with $0\ne v\in\mathbb E^n$ and pairwise distinct nonzero scalars $\alpha_i$. Because two lines cannot cover $\Gamma$, we may choose $s\in\Gamma$ such that $s\notin\mathbb E v$ and $s+c\notin\mathbb E v.$ Choose $\lambda\in(\mathbb E^n)^*$ with $\lambda(s+c)=0$ and $\lambda(v)=1$. Then, $X_{s,\lambda}$ is inner, and $X_{s,\lambda}F=\sum\limits_{i=1}^m z_i\alpha_i u_{a_i+s}$ belongs to $\mathcal I$ and has exactly $m$ nonzero terms. However, the vectors $(a_i+s)+q=\alpha_i v+s$ are pairwise linearly independent, because $s$ and $v$ are linearly independent and $\alpha_i$ are distinct. Applying the above argument to $X_{s,\lambda}F$ produces a nonzero element of $\mathcal I$ with less than $m$ terms, again contradicting minimality. Therefore, $m=1$, and $zu_a\in\mathcal I$ for some $0\neq z\in\mathbb E$ and $a\in\Gamma$.
		
		Finally, fix $b\in\Gamma$. Since $nq\notin\Gamma$, both $a+q$ and $b+nq-\ell(t)$ are nonzero. Then there exists $d\in\Gamma$ such that $d+nq-\ell(t)\notin\mathbb E(a+q)$ and $d+q\notin\mathbb E\bigl(b+nq-\ell(t)\bigr).$ Taking into account that $d+nq-\ell(t)=(a+q)+(d-a+c)$ and $b+nq-\ell(t)=(d+q)+(b-d+c),$ we derive that each of the pairs $(a+q,d-a+c)$ and $(d+q,b-d+c)$ is linearly independent. 
		
		We may therefore choose $\lambda_1,\lambda_2\in(\mathbb E^n)^*$ satisfying
		$$\lambda_1(d-a+c)=0, \quad \lambda_1(a+q)=1, \quad \lambda_2(b-d+c)=0, \quad \lambda_2(d+q)=1.$$
		The corresponding operator $X_{d-a,\lambda_1}$ is  inner and $X_{d-a,\lambda_1}(zu_a)=zu_d\in\mathcal I.$ For every $w\in\mathbb E$, the operator $X_{b-d,(w/z)\lambda_2}$ is also inner, and hence $X_{b-d,(w/z)\lambda_2}(zu_d)=wu_b\in\mathcal I.$ Consequently, $\mathbb E u_b\subseteq\mathcal I$ for every $b\in\Gamma$, and therefore $\mathcal I=\mathcal L$. 
	\end{proof}
	
	Next, we relate the simple monomial algebra $\mathcal L$ to the Cantarini--Kac construction of type $S$ by realizing it as a subalgebra of a derived central quotient.
	
	\begin{proposition}
		Suppose that $\mathcal L$ is simple. Then there exists an algebra $\mathcal S=S(\mathcal A,\mathfrak g)$ together with an embedding $\mathcal L\hookrightarrow\mathcal S'/\bigl(\mathcal S'\cap Z(\mathcal S)\bigr).$
	\end{proposition}
	\begin{proof}
		We retain the notation introduced in the proof of Theorem~\ref{thm4.1}. Set $\Lambda=\Gamma+\mathbb Zq.$ The additive group $\Lambda$ is torsion-free, so its group algebra $\mathcal A=\mathbb E[\Lambda] =\bigoplus\limits_{\gamma\in\Lambda}\mathbb E x^\gamma$ is a unital commutative domain. Choose $M\in\operatorname{SL}_n(\mathbb E)$ such that $Mc\in\mathbb E e_1$, where $e_1$ is the first standard basis vector of $\mathbb E^n$, and define $\mathbb E$-linear derivations of $\mathcal A$ by
		$$D_i(x^\gamma)=-(M\gamma)_i x^\gamma, \qquad\Delta_1=x^cD_1, \qquad \Delta_i=D_i, \quad 2\le i\le n.$$
		Since the derivations $D_i$ commute, the $\Delta_i$ also commute. They are linearly independent over $\mathcal A$. Thus $\mathfrak g=\operatorname{Span}_{\mathbb C}\{\Delta_1,\ldots,\Delta_n\}$ is an $n$-dimensional abelian Lie algebra of derivations of $\mathcal A$.
		
		We next show that $\mathcal A$ is $\mathfrak g$-simple. Let $\mathcal I$ be a nonzero $\mathfrak g$-invariant associative ideal of $\mathcal A$. Then $\mathcal I$ is invariant under $\mathbb E[D_1,\ldots,D_n]$. Choose $0\ne F=\sum\limits_{j=1}^m z_jx^{\gamma_j}\in\mathcal I,$ where $\gamma_j\in\Lambda$ and $0\ne z_j\in\mathbb E$. Since $M$ is invertible, the joint eigenvalues $-M\gamma_1,\ldots,-M\gamma_m$ are pairwise distinct. Choose $P\in\mathbb E[T_1,\ldots,T_n]$ satisfying 
		$$P(-M\gamma_1)=1, \qquad P(-M\gamma_j)=0, \quad 2\le j\le m. $$
		It follows that $P(D_1,\ldots,D_n)F=z_1x^{\gamma_1}\in\mathcal I.$ Multiplying by $z_1^{-1}x^{-\gamma_1}$ yields $1\in\mathcal I$, so $\mathcal I=\mathcal A$. Thus $\mathcal A$ is $\mathfrak g$-simple.
		
		Let $\mathcal S=S(\mathcal A,\mathfrak g)$ be the associated Jacobian algebra, with bracket
		$$[f_1,\ldots,f_n]_{\mathcal S}=\det\bigl(\Delta_i(f_j)\bigr)_{i,j=1}^n.$$
		Define an $\mathbb E$-linear map $\Phi\colon\mathcal L\to\mathcal S$ by $\Phi(u_a)=x^{-a-q}$ for $a\in\Gamma.$ Distinct basis elements have distinct monomial images, so $\Phi$ is injective. Moreover, $D_i\bigl(\Phi(u_a)\bigr)=(M(a+q))_i\Phi(u_a).$ Since $\det(M)=1$ and $c-nq=-\ell(t)-q$, we obtain
		\begin{align*}
			[\Phi(u_{a_1}),\ldots,\Phi(u_{a_n})]_{\mathcal S}
			&=\det\bigl(M(a_1+q),\ldots,M(a_n+q)\bigr)x^{c-\sum\limits_{j=1}^n(a_j+q)}\\
			&=\det(a_1+q,\ldots,a_n+q)\,x^{-(a_1+\cdots+a_n+\ell(t)+q)}\\
			&=\Phi([u_{a_1},\ldots,u_{a_n}]).
		\end{align*}
		Hence $\Phi$ is an $n$-Lie algebra embedding. Since $\mathcal L$ is simple, we have $\mathcal L'=\mathcal L$ and $Z(\mathcal L)=0$. Therefore, $\Phi(\mathcal L)=\Phi(\mathcal L') \subseteq\mathcal S'$ and $\Phi(\mathcal L)\cap Z(\mathcal S)\subseteq\Phi(Z(\mathcal L))=0.$ The canonical projection $\mathcal S'\longrightarrow \mathcal S'/\bigl(\mathcal S'\cap Z(\mathcal S)\bigr)$ is thus injective on $\Phi(\mathcal L)$, yielding the required embedding.
	\end{proof}
	
	{\section{Embeddings into Cantarini--Kac algebras of type~$S$}}
	
	In this section, we construct explicit embeddings of the finite-dimensional vector product algebra $O^n$ and the Cantarini--Kac algebras of types $W$ and $SW$ into algebras of type~$S$.
	
	For the embedding of $O^n$, equip $\mathcal S=\mathbb F[[x_1,\ldots,x_{n-1},t]]$ with the standard Jacobian bracket.
	\begin{proposition}\label{prop:finite-simple-S-embedding}
		Every finite-dimensional simple $n$-Lie algebra embeds into the formal Jacobian algebra $\mathcal S$ of type~$S$.
	\end{proposition}
	
	\begin{proof}
		By Ling's classification~\cite{Ling}, it suffices to embed the vector product algebra $O^n$. Write $x_n=t$, and consider  $h\in\mathcal S$ defined by
		\begin{equation}\label{eq5.1}
			h^2 = 1-\sum_{j=1}^n x_j^2, \qquad h(0)=1.
		\end{equation}
		For the weighted bracket $[-,\ldots,-]_h=h[-,\ldots,-]_{\mathcal S}$, we have $[x_1,\ldots,x_n]_h=h$. Differentiating equation~\eqref{eq5.1} gives $h\,\partial_{x_i}h=-x_i$. Expanding the Jacobian determinant along its last column, we obtain
		$$[x_1,\ldots,\widehat{x_i},\ldots,x_n,h]_h=(-1)^{n-i}h\,\partial_{x_i}h=(-1)^{n+1-i}x_i,\qquad 1\leq i\leq n.$$
		Thus, the linear map defined by
		$e_i\mapsto x_i$ for $1\leq i\leq n$ and $e_{n+1}\mapsto h$
		preserves the bracket. Since $O^n$ is simple and this map is nonzero, it is injective.
		Since $h(0)=1$, the element $h$ is invertible in $\mathcal S$. 
		As in the proof of Proposition~\ref{prop3.3}, a change of variables
		gives an isomorphism from the weighted bracket on $\mathcal S$ to the
		standard Jacobian bracket. Composing the embedding above with this
		isomorphism gives the required embedding.
	\end{proof}
	
	Next, we consider the constructions of types $W$ and $SW$. Let $\mathcal A$ be a commutative associative algebra over a field $\mathbb F$ of characteristic zero. For type~$W$, fix a Lie subalgebra $\mathfrak g\subseteq\operatorname{Der}(\mathcal A)$ with ordered basis $D_1,\ldots,D_{n-1}$ and assume that $\mathcal A$ is $\mathfrak g$-simple. For type~$SW$, fix a nonzero derivation $D\in\operatorname{Der}(\mathcal A)$ and assume that $\mathcal A$ is $D$-simple.
	
	Let $u$ be an indeterminate and set $\mathcal B=\mathcal A[u,u^{-1}]$, extend each $D_i$ to $\mathcal B$ and define a derivation $E_0$ of
	$\mathcal B$ by
	$$
	D_i(au^r)=D_i(a)u^r,\qquad
	E_0=u^{2-n}\partial_u,
	\qquad a\in\mathcal A,\ r\in\mathbb Z.
	$$
	Set $\mathfrak h=\mathbb F E_0+\mathfrak g$. We use the ordered bases $\{D_1,\ldots,D_{n-1}\}$ and $\{E_0,D_1,\ldots,D_{n-1}\}$ in the $W$ and $S$ constructions, respectively.
	
	\begin{theorem}
		The map $\Phi\colon W(\mathcal A,\mathfrak g)\rightarrow S(\mathcal B,\mathfrak h),$ $\Phi(f)=uf,$ is an embedding of $n$-Lie algebras.
	\end{theorem}
	\begin{proof}
		Clearly, $\mathfrak h$ is a Lie subalgebra of $\operatorname{Der}(\mathcal B)$. Moreover, $E_0\notin\mathfrak g$,
		and hence $\dim_{\mathbb F}\mathfrak h=n$. Let $\mathcal J$ be a nonzero $\mathfrak h$-invariant associative
		ideal of $\mathcal B$. Among the nonzero elements of $\mathcal J$,
		choose one with the fewest nonzero terms $F=\sum\limits_{r\in T}a_ru^r,$
		where $T\subseteq\mathbb Z$ is finite and $a_r\ne0$ for every
		$r\in T$. Fix $k\in T$ and set $G=(a_ku^{-k})F\in\mathcal J$.
		By Theorem~\ref{thm2.3}, $\mathcal A$ has no zero divisors,
		so $G$ has exactly $|T|$ nonzero terms and its constant term is
		$a_k^2\ne0$.
		
		If $|T|>1$, then $\mathfrak h$-invariance gives
		$$
		E_0(G)=\sum_{r\in T\setminus\{k\}}
		(r-k)a_ka_r u^{r-k+1-n}\in\mathcal J.
		$$
		Then $E_0(G)$ has $|T|-1$ nonzero terms.
		This contradicts the minimality of $|T|$. Hence $T=\{k\}$, and
		$G=a_k^2$ is a nonzero element of $\mathcal J\cap\mathcal A$.
		
		Both $\mathcal J\cap\mathcal A$ and $\mathcal A^2$ are nonzero
		$\mathfrak g$-invariant ideals of $\mathcal A$, so
		$\mathfrak g$-simplicity gives
		$\mathcal J\cap\mathcal A=\mathcal A^2=\mathcal A$.
		In particular, $\mathcal A\subseteq\mathcal J$, and for every
		$r\in\mathbb Z$ we have
		$$
		\mathcal A u^r=\mathcal A(\mathcal A u^r)\subseteq\mathcal J.
		$$
		It follows that $\mathcal J=\mathcal B$, proving that $\mathcal B$ is
		$\mathfrak h$-simple. Hence $S(\mathcal B,\mathfrak h)$ is an algebra
		of type~$S$.
		
		For $f_1,\ldots,f_n\in\mathcal A$, we have $E_0(uf_j)=u^{2-n}f_j$ and $D_i(uf_j)=uD_i(f_j).$ Consequently,
		\begin{align*}
			[\Phi(f_1),\ldots,\Phi(f_n)]_{\mathrm S}=u[f_1,\ldots,f_n]_{\mathrm W}=\Phi([f_1,\ldots,f_n]_{\mathrm W}).
		\end{align*} 
		Thus, $\Phi$ preserves the bracket. Since the coefficient of $u$
		in $\Phi(f)=uf$ is $f$, the map $\Phi$ is injective with image
		$u\mathcal A$.
	\end{proof}
	
	We now turn to the $SW$ construction. Set $\mathcal B=\mathcal A[x_1,\ldots,x_{n-1}]$ and extend $D$ to $\mathcal B$ by
	$$D\bigl(ax_1^{m_1}\cdots x_{n-1}^{m_{n-1}}\bigr)=D(a)x_1^{m_1}\cdots x_{n-1}^{m_{n-1}}.$$
	The derivations $\partial_{x_1},\ldots,\partial_{x_{n-1}},-D$ commute. Let $\mathfrak g$ denote their $\mathbb F$-linear span. They define the Jacobian bracket
	\begin{equation}\label{eq5.2}
		[F_1,\ldots,F_n]_{\mathrm S}
		=\det\begin{pmatrix}
			\partial_{x_1}(F_1)&\cdots&\partial_{x_1}(F_n)\\
			\vdots&&\vdots\\
			\partial_{x_{n-1}}(F_1)&\cdots&\partial_{x_{n-1}}(F_n)\\
			-D(F_1)&\cdots&-D(F_n)
		\end{pmatrix}.
	\end{equation}
	For $f\in\mathcal A$, write $f^{\langle k\rangle}$ for the corresponding element of the $k$th summand of
	$$SW(\mathcal A,D)=\bigoplus_{k=1}^{n-1}\mathcal A^{\langle k\rangle}.$$
	
	\begin{theorem}
		The Lie algebra $\mathfrak g$ has dimension $n$, and $\mathcal B$ is $\mathfrak g$-simple. The linear map
		$$\varphi\colon SW(\mathcal A,D)\longrightarrow S(\mathcal B,\mathfrak g),\qquad \varphi\bigl(f^{\langle k\rangle}\bigr)=x_kf,\quad 1\leq k\leq n-1$$
		is an embedding of $n$-Lie algebras.
	\end{theorem}
	
	\begin{proof} Consider a linear relation among $\partial_{x_1},\ldots,\partial_{x_{n-1}},-D$. Restricting it to $\mathcal A$ shows that the coefficient of $-D$ is zero. Evaluating the remaining relation on $ax_j$, with $0\ne a\in\mathcal A$, shows that the coefficient of $\partial_{x_j}$ is zero for each $j$. Hence $\dim_{\mathbb F}\mathfrak g=n$.
		
		Let $\mathcal I$ be a nonzero $\mathfrak g$-invariant associative ideal of $\mathcal B$, and choose a nonzero polynomial $F\in\mathcal I$ of least total degree. If $F$ were nonconstant, some partial derivative of $F$ would be nonzero and have smaller total degree, contradicting the choice of $F$. Thus, $\mathcal I\cap\mathcal A$ is a nonzero $D$-invariant ideal of $\mathcal A$, and $D$-simplicity gives $\mathcal A\subseteq\mathcal I$. Since $\mathcal A^2$ is also a nonzero $D$-invariant ideal, we have $\mathcal A^2=\mathcal A$. Consequently, for every monomial $x_1^{m_1}\cdots x_{n-1}^{m_{n-1}}$,
		$$\mathcal A x_1^{m_1}\cdots x_{n-1}^{m_{n-1}}=\mathcal A\bigl(\mathcal A x_1^{m_1}\cdots x_{n-1}^{m_{n-1}}\bigr)\subseteq\mathcal I.$$
		Hence $\mathcal I=\mathcal B$, proving that $\mathcal B$ is $\mathfrak g$-simple.
		
		The uniqueness of polynomial coefficients shows that $\varphi$ is injective, with image $\bigoplus_{k=1}^{n-1}\mathcal A x_k$. To verify that $\varphi$ preserves the bracket, it suffices by multilinearity to consider arguments from individual summands. If the $k$th summand is absent, the $SW$ bracket vanishes. The images of the arguments are then independent of $x_k$, so the $k$th row of \eqref{eq5.2} is zero and the Jacobian bracket vanishes as well.
		
		Suppose that every summand occurs, with exactly one occurring twice. Let the $k$th summand be the repeated one, with corresponding entries $f^{\langle k\rangle}$ and $g^{\langle k\rangle}$. Expanding \eqref{eq5.2} along the last row gives
		\begin{align*}
			&[x_1f_1,\ldots,x_{k-1}f_{k-1},x_kf,x_kg,x_{k+1}f_{k+1},\ldots,x_{n-1}f_{n-1}]_{\mathrm S}\\
			&\qquad=(-1)^{k+n-1}x_k\big(D(f)g-fD(g)\big)\prod_{\substack{1\leq i\leq n-1\\ i\ne k}}f_i\\
			&\qquad=\varphi\big([f_1,\dots,f_{k-1},f,g,f_{k+1},\dots,f_{n-1}]_{\mathrm{SW}}\big).
		\end{align*}
		Hence $\varphi$ preserves the bracket and is the required embedding.
	\end{proof}
	
	\section{Jacobian and Wronskian $n$-ary brackets with fixed columns}
	
	Jumaniyozov and Omirov~\cite{JumaniyozovOmirov} studied Jacobian and Wronskian brackets with one fixed column. Nuratdinov and Gaybullaev~\cite{NuratdinovGaybullaev} treated the case of two fixed columns. We consider an arbitrary number of fixed columns. We recall the criterion for the Jacobian bracket to satisfy the fundamental identity and prove its Wronskian analogue. We also show that no Jacobian bracket obtained in this way defines a simple $n$-Lie algebra. 
	
	Let $m\geq 1$, set $N=n+m-1$, and write $\mathcal N=\{0,\ldots,N\}$. Let $\mathcal A$ be a commutative associative algebra over a field $\mathbb F$ of characteristic zero, and let $d_1,\ldots,d_N$ be pairwise commuting derivations of $\mathcal A$. Fix a matrix $A=(a_{r,s})\in M_{N+1,m}(\mathcal A)$ whose rows are indexed by $\mathcal N$, and denote its $s$th column by $\mathbf a_s=(a_{0,s},\ldots,a_{N,s})^{\mathsf T}$. In both determinant formulas below, the fixed columns are $\mathbf a_1,\ldots,\mathbf a_m$. We denote the Jacobian and Wronskian operations by $\mathrm J$ and $\mathrm W$, respectively.
	
	For each $n$-element subset $I=\{i_1<\cdots<i_n\}$ of $\mathcal N$, define $$\pi^{(i_1,\ldots,i_n)} = (-1)^{i_1+\cdots+i_n+n(n-1)/2}\det A_{I^c},$$
	where $A_{I^c}$ is the submatrix of $A$ formed by the rows indexed by $I^c=\mathcal N\setminus I$, in increasing order. Extend $\pi$ to all ordered $n$-tuples in $\mathcal N^n$ by skew-symmetry, setting it equal to zero on tuples with repeated entries. We write $\mathbf u=(u_2,\ldots,u_n)\in\mathcal N^{n-1}$ and $\mathbf v=(v_1,\ldots,v_n)\in\mathcal N^n$, and abbreviate $\pi^{(v_1,\ldots,v_n)}$ to $\pi^{\mathbf v}$.
	
	For the Jacobian construction, let $d_0$ be a derivation of $\mathcal A$ commuting with $d_1,\ldots,d_N$. For $f\in\mathcal A$, set $d(f)=\bigl(d_0(f),d_1(f),\ldots,d_N(f)\bigr)^{\mathsf T}$. For $f_1,\ldots,f_n\in\mathcal A$, define the $n$-ary bracket associated with $A$ by \begin{equation}\label{eq6.1}
		[f_1,\ldots,f_n]_{\mathrm J(A)}=\det\bigl(\,d(f_1)\ \cdots\ d(f_n)\,\bigm|\,A\,\bigr).
	\end{equation}
	Laplace expansion along the first $n$ columns gives $[f_1,\ldots,f_n]_{{\mathrm J}(A)}=\sum\limits_{\mathbf v\in\mathcal N^n}\pi^{\mathbf v}\prod\limits_{p=1}^n d_{v_p}(f_p).$ This skew-symmetric operation satisfies the Leibniz rule~\eqref{eq2.3}.
	
	For $\mathbf v=(v_1,\ldots,v_n)$, write $\mathbf v_k(r)$ for the tuple obtained by replacing $v_k$ with $r$. For each $\mathbf u\in\mathcal N^{n-1}$ and $\mathbf v\in\mathcal N^n$, define
	$$C_{\mathbf u,\mathbf v} = \sum_{r=0}^{N}\left( \pi^{(r,\mathbf u)}d_r\bigl(\pi^{\mathbf v}\bigr) - \sum_{k=1}^{n} \pi^{\mathbf v_k(r)}d_r\bigl(\pi^{(v_k,\mathbf u)}\bigr)\right).$$
	
	The following theorem from~\cite{CNO} characterizes when the $n$-ary bracket $[-,\ldots,-]_{{\mathrm J}(A)}$, together with the associative product on $\mathcal A$, defines a Poisson $n$-Lie algebra structure on $\mathcal A$.
	
	\begin{theorem}\label{thm6.1}
		The bracket~\eqref{eq6.1} defines a Poisson $n$-Lie algebra structure on $\mathcal A$ if and only if 
		\begin{equation}\label{eq6.2}
			\sum_{\substack{\mathbf u\in\mathcal N^{n-1}\\
					\mathbf v\in\mathcal N^n}}C_{\mathbf u,\mathbf v}
			\prod_{q=2}^{n} d_{u_q}(y_q)
			\prod_{p=1}^{n} d_{v_p}(f_p)=0
		\end{equation}
		for all $y_2,\ldots,y_n,f_1,\ldots,f_n\in\mathcal A$.
	\end{theorem}
	
	In fact, the left-hand side of~\eqref{eq6.2} equals
	$$\bigl[[f_1,\ldots,f_n]_{{\mathrm J}(A)},y_2,\ldots,y_n\bigr]_{{\mathrm J}(A)} - \sum_{k=1}^{n} \bigl[f_1,\ldots,f_{k-1},[f_k,y_2,\ldots,y_n]_{{\mathrm J}(A)}, f_{k+1},\ldots,f_n\bigr]_{{\mathrm J}(A)},$$
	whose vanishing is precisely the fundamental  identity \eqref{eq2.1}.
	
	\begin{proposition}
		For every $m\geq 1$, no choice of the matrix $A$ makes $\mathcal A$ a simple $n$-Lie algebra under the determinant bracket~\eqref{eq6.1}.
	\end{proposition}
	\begin{proof}
		Suppose that \eqref{eq6.1} defines a simple $n$-Lie algebra. Its bracket values span $\mathcal A$ and, by expansion along the first fixed column, lie in $\mathcal J=\sum\limits_{r=0}^{N}a_{r,1}\mathcal A$. Hence $\mathcal J=\mathcal A$.
		
		Each entry of $\mathbf a_1$ lies in $\mathcal J$, so $\mathbf a_1=B\mathbf a_1$ for some $B\in M_{n+m}(\mathcal A)$. Working in the unitization $\mathcal A^+=\mathbb F1\oplus\mathcal A$, we apply the adjugate of $I_{n+m}-B$ to $(I_{n+m}-B)\mathbf a_1=0$ and obtain $\det(I_{n+m}-B)\mathbf a_1=0$. Since $\det(I_{n+m}-B)\equiv1\pmod{\mathcal A}$, the element $e=1-\det(I_{n+m}-B)$ belongs to $\mathcal A$ and satisfies $ea_{r,1}=a_{r,1}$ for every $r$. It follows that $ex=x$ for every $x\in\mathcal J=\mathcal A$. Thus $e$ is the identity of $\mathcal A$.
		
		Every derivation $d$ of $\mathcal A$ annihilates $e$, since $d(e)=d(e^2)=2d(e)$. Substituting $e$ into \eqref{eq6.1} therefore gives a zero column, so $[e,\mathcal A,\ldots,\mathcal A]_{{\mathrm J}(A)}=0$. Hence, $\mathbb F e$ is a nonzero central ideal. Simplicity forces $\mathcal A=\mathbb F e$, so the bracket vanishes identically, which is a contradiction.
	\end{proof}
	
	For the Wronskian construction, take $d_0=\operatorname{id}_{\mathcal A}$ and set $j(f)=(f,d_1(f),\ldots,d_N(f))^{\mathsf T},  f\in\mathcal A.$ The fixed matrix $A$ defines the Wronskian bracket by
	\begin{equation}\label{eq6.3}
		[f_1,\ldots,f_n]_{\mathrm W(A)}=\det\bigl(\,j(f_1)\ \cdots\ j(f_n)\,\bigm|\,A\,\bigr).
	\end{equation}
	Expansion along the first $n$ columns now gives $[f_1,\ldots,f_n]_{{\mathrm W}(A)}=\sum\limits_{\mathbf v\in\mathcal N^n}\pi^{\mathbf v}\prod\limits_{p=1}^n d_{v_p}(f_p).$
	
	Set 
	$$C^{\mathrm W}_{\mathbf u,\mathbf v}=\sum_{r=1}^{N} \left(\pi^{(r,\mathbf u)}d_r\bigl(\pi^{\mathbf v}\bigr) -\sum_{k=1}^{n} \pi^{\mathbf v_k(r)}d_r\bigl(\pi^{(v_k,\mathbf u)}\bigr)\right).$$
	The following theorem gives the analogue of the criterion in Theorem~\ref{thm6.1}. 
	
	\begin{theorem}
		The bracket~\eqref{eq6.3} defines an $n$-Lie algebra structure on $\mathcal{A}$ if and only if
		\begin{equation}\label{eq6.4}
			\sum_{\substack{\mathbf u\in\mathcal N^{n-1}\\
					\mathbf v\in\mathcal N^n}}
			C^{\mathrm W}_{\mathbf u,\mathbf v}\prod_{q=2}^{n} d_{u_q}(y_q)\prod_{p=1}^{n} d_{v_p}(f_p)=0
		\end{equation}
		for all $y_2,\ldots,y_n,f_1,\ldots,f_n\in\mathcal A$.
	\end{theorem}
	
	\begin{proof}
		Let $t$ be an indeterminate and set $\mathcal R=\mathcal A\otimes_{\mathbb F}\mathbb F[t,t^{-1}]$. Write $ft^k$ for $f\otimes t^k$. Define commuting derivations $\widetilde d_0,\ldots,\widetilde d_N$ of $\mathcal R$ by
		$$\widetilde d_0(ft^k)=kft^k,\qquad\widetilde d_r(ft^k)=d_r(f)t^k,\quad 1\leq r\leq N.$$
		Set $A_t=(t^{1-n}\mathbf a_1,\mathbf a_2,\ldots,\mathbf a_m)$ and denote by $[-,\ldots,-]_{\mathrm J(A_t)}$ the Jacobian operation on $\mathcal R$ determined by $A_t$ and $\widetilde d_0,\ldots,\widetilde d_N$. Then $\widetilde d_r(ft)=t\,d_r(f)$ for every $r\in\mathcal N$. Thus, on evaluating the Jacobian determinant at $f_1t,\ldots,f_nt$, each of the first $n$ columns contributes a factor of $t$, and the first fixed column contributes a factor of $t^{1-n}$. It follows that
		$$[f_1t,\ldots,f_nt]_{\mathrm J(A_t)}=t^n t^{1-n}[f_1,\ldots,f_n]_{\mathrm W(A)}=t[f_1,\ldots,f_n]_{\mathrm W(A)}.$$
		In particular, the map $f\mapsto ft$ identifies the Wronskian operation on $\mathcal A$ with the restriction of the Jacobian operation to $\mathcal A t$. Applying this equality to both the inner and outer brackets shows that each term of the Jacobian fundamental identity on $\mathcal A t$ is $t$ times the corresponding Wronskian term.
		
		We next compute the coefficients $C_{\mathbf u,\mathbf v}(A_t)$. Since $A_t$ is obtained from $A$ by multiplying its first column by $t^{1-n}$, its signed complementary minor indexed by $\mathbf v$ is $t^{1-n}\pi^{\mathbf v}$. Hence
		$$\widetilde d_r(t^{1-n}\pi^{\mathbf v})=
		\begin{cases}
			(1-n)t^{1-n}\pi^{\mathbf v}, & r=0,\\
			t^{1-n}d_r(\pi^{\mathbf v}), & 1\leq r\leq N.
		\end{cases}$$
		Writing $\mathbf v_k(0)$ for the tuple obtained from $\mathbf v$ by replacing its $k$th entry with $0$, we obtain
		$$C_{\mathbf u,\mathbf v}(A_t)=t^{2-2n}C^{\mathrm W}_{\mathbf u,\mathbf v}+(1-n)t^{2-2n}\left(\pi^{(0,\mathbf u)}\pi^{\mathbf v}-\sum_{k=1}^{n} \pi^{\mathbf v_k(0)}\pi^{(v_k,\mathbf u)}\right).$$
		The expression in parentheses vanishes by the quadratic Pl\"ucker relation for the signed complementary minors of $A$ (see~\cite{CNO}). Consequently, we have 
		\begin{equation}\label{eq6.5} 
			C_{\mathbf u,\mathbf v}(A_t)=t^{2-2n}C^{\mathrm W}_{\mathbf u,\mathbf v}.
		\end{equation}
		
		Fix $f_1,\ldots,f_n,y_2,\ldots,y_n\in\mathcal A$ and apply Theorem~\ref{thm6.1} to $f_1t,\ldots,f_nt,y_2t,\ldots,y_nt$. Substituting~\eqref{eq6.5} into the resulting expansion and cancelling the common factor $t$, we find that the difference between the left- and right-hand sides of the fundamental identity for the Wronskian bracket $[-,\ldots,-]_{\mathrm W(A)}$ is
		$$\sum_{\mathbf u,\mathbf v}C^{\mathrm W}_{\mathbf u,\mathbf v}\prod_{q=2}^{n} d_{u_q}(y_q)\prod_{p=1}^{n} d_{v_p}(f_p).$$
		Thus, the bracket \eqref{eq6.3} satisfies the fundamental identity if and only if~\eqref{eq6.4} holds.
	\end{proof}
	
	\begin{corollary} Let $\mathcal{A}$ be a unital commutative associative algebra. Then the bracket~\eqref{eq6.3} defines a generalized Poisson $n$-Lie algebra structure on $\mathcal A$ if and only if ~\eqref{eq6.4} holds.
	\end{corollary}
	
	For each $m\geq 1$, we construct a family of $n$-ary brackets on a Laurent polynomial algebra by letting the first of the $m$ fixed columns depend on the parameter $s\in\mathbb C$. On the Laurent monomial basis, each bracket takes the form~\eqref{eq4.1}, and Theorem~\ref{thm4.1} yields simplicity for every value of the parameter.
	
	\begin{example}
		Fix an integer $m\geq 1$ and choose positive real numbers $\lambda_1,\ldots,\lambda_m$ such that $1,\lambda_1,\ldots,\lambda_m$ are linearly independent over $\mathbb Q$. Consider the Laurent polynomial algebra $\mathcal A=\mathbb C[x_1^{\pm1},\ldots,x_{n-1}^{\pm1},          t_1^{\pm1},\ldots,t_m^{\pm1}]$ with the ordered family of commuting derivations
		$$x_1\partial_{x_1},\ldots,x_{n-1}\partial_{x_{n-1}},\partial_{t_1},\ldots,\partial_{t_m}.$$
		For $s\in\mathbb C$, let the matrix of fixed columns be
		$$A=\begin{pmatrix} B\\ I_m \end{pmatrix},\qquad B=-\sum_{j=1}^{m}\lambda_j t_j E_{2j}+s t_1\bigl(\lambda_1 E_{21}-\mathrm{i}E_{11}\bigr),$$
		where $E_{ij}$ denotes the $n\times m$ matrix unit in position $(i,j)$ and $\mathrm{i}^2=-1$.
		
		Using the identity block $I_m$ to clear the entries of $B$, we consider the following $n$-ary bracket
		\begin{equation}\label{eq6.6}
			[f_1,\ldots,f_n]_{\mathrm W(A)} = \det\bigl(D_r(f_j)\bigr)_{\substack{0\leq r\leq n-1\\1\leq j\leq n}},
		\end{equation}
		where 
		$$D_0=\operatorname{id}_{\mathcal A}+\mathrm{i}s t_1\partial_{t_1}, \ D_1=x_1\partial_{x_1}+(1-s)\lambda_1t_1\partial_{t_1}+\sum_{j=2}^{m}\lambda_jt_j\partial_{t_j}, \ D_r=x_r\partial_{x_r}, \ 2\leq r\leq n-1.$$
		
		Each Laurent monomial $u_g=x^at^k$, indexed by
		$g=(a,k)\in G=\mathbb Z^{n-1}\oplus\mathbb Z^m$, is a common eigenvector of these operators. The column of its eigenvalues is $q+\ell_s(a,k)$, where $q=(1,0,\ldots,0)^{\mathsf T}$ and $\ell_s\colon G\to\mathbb C^n$ is the additive map given by
		$$\ell_s(a,k)=\left(\mathrm{i}s k_1,\,a_1+(1-s)\lambda_1k_1+\sum_{j=2}^{m}\lambda_jk_j,\,a_2,\ldots,a_{n-1}\right)^{\mathsf T}.$$
		Since $u_g u_h=u_{g+h}$, the bracket \eqref{eq6.6} on the monomial basis has the form~\eqref{eq4.1} with shift $t=0$.
		
		We verify the three conditions of Theorem~\ref{thm4.1}. First, the vectors $\ell_s(a,0)=(0,a_1,\ldots,a_{n-1})^{\mathsf T}$ span $\{0\}\times\mathbb C^{n-1}$ over $\mathbb C$, so $\ell_s(G)\cup\{q\}$ spans $\mathbb C^n$. Next, if $\ell_s(a,k)=0$, the first coordinate gives $sk_1=0$, and the second therefore gives $a_1+\sum\limits_{j=1}^{m}\lambda_jk_j=0.$ By the linear independence of $1,\lambda_1,\ldots,\lambda_m$ over $\mathbb Q$, we have $a_1=0$ and $k=0$. The remaining coordinates give $a_2=\cdots=a_{n-1}=0$. Thus, $\ell_s$ is injective.
		
		Finally, suppose that $\ell_s(a,k)=nq$. The first coordinate gives $sk_1=-\mathrm{i}n$. Substitution into the second yields $a_1+\sum\limits_{j=1}^{m}\lambda_jk_j=-\mathrm{i}n\lambda_1,$ which is impossible since the left-hand side is real and the right-hand side has a nonzero imaginary part. Hence, $nq\notin\ell_s(G)$. It follows from Theorem~\ref{thm4.1} that $\mathcal L:=(\mathcal A,[-,\ldots,-]_{\mathrm W(A)})$ is simple for every $s\in\mathbb C$. Its Laurent monomial basis is indexed by the infinite group $G$, so $\mathcal L$ is infinite-dimensional.
	\end{example}
	It remains open to characterize the matrices $A$ for which the Wronskian bracket~\eqref{eq6.3} defines a simple $n$-Lie algebra.
	
	\section{Simplicity of the derived central quotient}\label{sec7}
	
	Throughout this section, $\mathcal{GP}$ denotes a unital simple generalized Poisson $n$-Lie algebra. Our main result here is that the derived central quotient $\mathcal{GP}'/\bigl(\mathcal{GP}'\cap Z(\mathcal{GP})\bigr)$ is a simple $n$-Lie algebra. 
	
	We first establish several auxiliary lemmas to prove the main result of this section.
	\begin{lemma}\label{lem7.1}
		Let $\mathcal{A}$ be a commutative associative algebra with no nonzero nilpotent elements. Then the only nilpotent operator in $\Der(\mathcal{A})+P_{\mathcal{A}}$ is the zero operator.
	\end{lemma}
	\begin{proof} Let $T=\delta+P_b$, where $\delta\in\Der(\mathcal{A})$ and $b\in\mathcal{A}$, and suppose that $T^k=0$ for some integer $k\geq1$. For $a\in \mathcal{A}$, define $\partial_a\colon\End(\mathcal{A})\to\End(\mathcal{A})$ by $\partial_a(U)=[U,P_a]$. For $U,V\in\End(\mathcal{A})$ the equality $\partial_a(UV)=\partial_a(U)V+U\partial_a(V)$ implies that $\partial_a\in \operatorname{Der}\bigl(\operatorname{End}(\mathcal{A})\bigr)$. Since $\partial_a(T)=P_{\delta(a)}$ and $\partial_a^2(T)=0$, applying the Leibniz rule repeatedly to  $T^k$, we obtain 
		$$0=\partial_a^k(T^k)=k!P_{\delta(a)^k}.$$
		Only the terms in which $\partial_a$ acts once on each of the $k$ factors remain.  Evaluation at $\delta(a)$ gives  $\delta(a)^{k+1}=0$, so $\delta(a)=0$ for every $a\in \mathcal{A}$.  Now $T=P_b$, and evaluating $P_b^k=0$ at $b$ gives $b^{k+1}=0$.  Hence $b=0$.
	\end{proof}
	
	Next, we use Theorem~\ref{thm2.3} and Lemma~\ref{lem7.1} to relate the simplicity of $\mathcal{GP}$ to the structure of its underlying associative algebra and its inner derivations.

	\begin{lemma}\label{lem7.2}
		The underlying associative algebra $\mathcal{GP}_{\mathcal A}$ is a domain, and every nilpotent inner derivation of $\mathcal{GP}$ is zero.
	\end{lemma}
	\begin{proof}
		Fix $X=(x_1,\ldots,x_{n-1})\in\mathcal{GP}^{n-1}$ and set $c=[x_1,\ldots,x_{n-1},1]$. By the generalized Leibniz identity~\eqref{eq2.4}, we obtain
		\begin{equation}\label{eq:gp-derived-first-order}
			D_X=\operatorname{ad}(x_1,\ldots,x_{n-1})-P_c\in\Der(\mathcal{GP}_{\mathcal A}).
		\end{equation}
		Since $P_c$ preserves every associative ideal, such an ideal is invariant under $D_X$ if and only if it is invariant under $\operatorname{ad}(x_1,\ldots,x_{n-1})$. Hence the associative ideals invariant under all derivations of the form~\eqref{eq:gp-derived-first-order} are precisely the generalized Poisson ideals of $\mathcal{GP}$. 
		
		Therefore, the simplicity of $\mathcal{GP}$ implies that $\mathcal{GP}_{\mathcal A}$ is differentially simple with respect to this family of derivations. By Theorem~\ref{thm2.3}, $\mathcal{GP}_{\mathcal A}$ is a domain. Since the elementary inner derivations span $\Inder(\mathcal{GP})$, \eqref{eq:gp-derived-first-order} gives $\Inder(\mathcal{GP})
		\subseteq \Der(\mathcal{GP}_{\mathcal A})+P_{\mathcal{GP}_{\mathcal A}}.$ Applying Lemma~\ref{lem7.1} to the domain $\mathcal{GP}_{\mathcal A}$, we conclude that every nilpotent inner derivation of $\mathcal{GP}$ is zero.
	\end{proof}
	
	\begin{remark}
		Let $\mathcal L$ be the underlying $n$-Lie algebra of a Poisson or generalized Poisson $n$-Lie algebra whose associative algebra $\mathcal A$ has no nonzero nilpotent elements. The corresponding Leibniz rule gives $\Inder(\mathcal L)\subseteq\Der(\mathcal A)+P_{\mathcal A}.$ Hence, every nilpotent inner derivation of $\mathcal L$ vanishes by Lemma~\ref{lem7.1}. The same conclusion holds for $S(\mathcal A,\mathfrak g)$ and $W(\mathcal A,\mathfrak g)$.
	\end{remark}
	
	For an ideal $\mathcal{I}$ of a commutative associative algebra $\mathcal{A}$, we set
	$$\sqrt{\mathcal{I}}=\{a\in\mathcal{A}\mid a^m\in\mathcal{I}  \text{ for some }m\geq 1\}.$$
	
	\begin{lemma}\label{lem7.4}
		Let $\mathcal U$ be a proper $n$-Lie ideal of $\mathcal{GP}'$. Then $$\mathcal I_{\mathcal U}:= \bigl\{ f\in\mathcal{GP} \mid [\mathcal{GP}f,\mathcal{GP},\ldots,\mathcal{GP}]\subseteq \mathcal U \bigr\} = \{0\}.$$
	\end{lemma}
	
	\begin{proof}
		We first show that every nonzero associative ideal $\mathcal I$ satisfying $[\mathcal I,\mathcal{GP}',\ldots,\mathcal{GP}']\subseteq\mathcal I$ equals $\mathcal{GP}$. Let $\mathcal K=\sqrt{\mathcal I}$. If all entries of $X=(x_1, \dots, x_{n-1})$ lie in $\mathcal{GP}'$, then $\mathcal I$ is invariant under both $\operatorname{ad}(X)$ and $D_X$.
		For $u\in\mathcal K$, choose $m\geq1$ such that $u^m\in\mathcal I$. Applying the Leibniz rule $m$ times, we obtain 
		\begin{equation}\label{eq7.2}
			D_X^m(u^m)\equiv m!\,D_X(u)^m\pmod{u\mathcal{GP}_{\mathcal A}}.
		\end{equation}
		Since $D_X$ preserves $\mathcal{I}$, we get $D_X^m(u^m)\in\mathcal I\subseteq\mathcal K$ and $u\mathcal{GP}_{\mathcal A}\subseteq\mathcal K$. Since $\mathcal K$ is radical, from \eqref{eq7.2}  it follows that $D_X(u)\in\mathcal K$. Hence,  $\operatorname{ad}(X)(u)\in\mathcal K$.
		
		We next prove by induction on $j$ that
		\begin{equation}\label{eq7.3}
			\bigl[\mathcal K,
			\underbrace{\mathcal{GP},\ldots,\mathcal{GP}}_{j},
			\underbrace{\mathcal{GP}',\ldots,\mathcal{GP}'}_{n-1-j}
			\bigr]\subseteq\mathcal K,
			\qquad 0\leq j\leq n-1.
		\end{equation}
		From $\operatorname{ad}(X)(u)\in\mathcal K$ we have the base of induction, i.e., for the case $j=0$. Suppose that  \eqref{eq7.3} holds for some $j<n-1$, and fix
		$$Y=(u,a_1,\ldots,a_j,b_1,\ldots,b_{n-2-j}),\qquad u\in\mathcal K,\quad a_i\in\mathcal{GP},\quad b_i\in\mathcal{GP}'.$$
		The induction hypothesis gives $\operatorname{ad}(Y)(\mathcal{GP}')\subseteq\mathcal K$. Since $\operatorname{ad}(Y)(\mathcal{GP})\subseteq\mathcal{GP}'$, we obtain $\operatorname{ad}(Y)^2(\mathcal{GP})\subseteq\mathcal K$.
		
		For $a\in\mathcal{GP}$, we have $[\operatorname{ad}(Y),P_a]=P_{D_Y(a)}$. Since multiplication operators commute, it follows that
		$$\bigl[[\operatorname{ad}(Y)^2,P_a],P_a\bigr]=\bigl[\operatorname{ad}(Y)P_{D_Y(a)}+P_{D_Y(a)}\operatorname{ad}(Y),P_a\bigr]=2P_{D_Y(a)^2}.$$
		Evaluating at $1$ and using $\operatorname{ad}(Y)^2(\mathcal{GP})\subseteq\mathcal K$ gives
		$$2D_Y(a)^2=\operatorname{ad}(Y)^2(a^2)-2a\operatorname{ad}(Y)^2(a)+a^2\operatorname{ad}(Y)^2(1)\in\mathcal K.$$
		As $\mathcal K$ is radical, $D_Y(a)\in\mathcal K$ for every $a\in\mathcal{GP}$. In particular, $c^2=\operatorname{ad}(Y)^2(1)-D_Y(c)\in\mathcal K, $ so $c\in\mathcal K$ as well. Hence, $\operatorname{ad}(Y)(a)=D_Y(a)+ca\in\mathcal K$ for every $a\in\mathcal{GP}$. By skew-symmetry, this proves \eqref{eq7.3} for $j+1$. Taking $j=n-1$, we conclude that $\mathcal K$ is a generalized Poisson ideal of $\mathcal{GP}$. Since $\mathcal K$ contains the nonzero ideal $\mathcal I$, simplicity gives $\mathcal K=\mathcal{GP}$. Thus $1\in\sqrt{\mathcal I}$, whence $1\in\mathcal I$ and $\mathcal I=\mathcal{GP}$.
		
		Now let $\mathcal U$ be a proper $n$-Lie ideal of $\mathcal{GP}'$. By definition, $\mathcal I_{\mathcal U}$ is an associative ideal. Fix $f\in\mathcal I_{\mathcal U}$ and a tuple $X$ with all entries in $\mathcal{GP}'$. Then $\operatorname{ad}(X)(\mathcal U)\subseteq\mathcal U$. For $a,x_2,\ldots,x_n\in\mathcal{GP}$, the fundamental identity~\eqref{eq2.1} gives
		$$[\operatorname{ad}(X)(af),x_2,\ldots,x_n]=\operatorname{ad}(X)([af,x_2,\ldots,x_n])-\sum_{i=2}^n[af,x_2,\ldots,\operatorname{ad}(X)(x_i),\ldots,x_n].$$
		The first term on the right belongs to $\mathcal U$ because $\operatorname{ad}(X)$ preserves $\mathcal U$, and each summand belongs to $\mathcal U$ by the definition of $\mathcal I_{\mathcal U}$. Moreover, $\operatorname{ad}(X)(af)-a\operatorname{ad}(X)(f)=D_X(a)f\in\mathcal{GP}f.$ It follows that $[a\operatorname{ad}(X)(f),x_2,\ldots,x_n]\in\mathcal U$ for all $a,x_2,\ldots,x_n\in\mathcal{GP}$. Thus, $\operatorname{ad}(X)(f)\in\mathcal I_{\mathcal U}$, proving that $[\mathcal I_{\mathcal U},\mathcal{GP}',\ldots,\mathcal{GP}']\subseteq\mathcal I_{\mathcal U}.$
		
		If $\mathcal I_{\mathcal U}$ were nonzero, the first part of the proof would give $\mathcal I_{\mathcal U}=\mathcal{GP}$. Taking $f=1$ in its defining condition would then yield $\mathcal{GP}'\subseteq\mathcal U$, contrary to the assumption that $\mathcal U$ is a proper ideal of $\mathcal{GP}'$. Hence, $\mathcal I_{\mathcal U}=0$.
	\end{proof}
	
	The following lemma gives a uniform bound on the derived length of the proper $n$-Lie ideals of $\mathcal{GP}'$.
	
	\begin{lemma}\label{lem7.5}
		Let $\mathcal U$ be a proper $n$-Lie ideal of $\mathcal{GP}'$. Then $\mathcal U^{(4)}=0$.
	\end{lemma}
	
	\begin{proof}
		By \eqref{eq2.2} and induction on $i$, each $\mathcal U^{(i)}$ is an ideal of
		$\mathcal{GP}'$, and
		\begin{equation}\label{eq:gp-derived-series-action}
			[\mathcal U^{(i+1)},\mathcal{GP},\ldots,\mathcal{GP}]\subseteq\mathcal U^{(i)},\qquad i\geq1.
		\end{equation}
		Fix $y_3,\ldots,y_n\in\mathcal{GP}$. The generalized Leibniz rule \eqref{eq2.4} and skew-symmetry give 
		\begin{equation}\label{eq7.5}
			[ab,t,y_3,\ldots,y_n]=[a,bt,y_3,\ldots,y_n]+[b,at,y_3,\ldots,y_n]-[1,abt,y_3,\ldots,y_n].
		\end{equation}
		All congruences below are taken modulo $\mathcal U$. For $s,t\in\mathcal U^{(2)}$ and $b\in\mathcal{GP}$, \eqref{eq:gp-derived-series-action} and \eqref{eq7.5} give \begin{equation}\label{eq7.6}[st,b,y_3,\ldots,y_n]\equiv-[1,bst,y_3,\ldots,y_n].
		\end{equation}
		
		Fix $v\in\mathcal U^{(3)}$ and $x_3,\ldots,x_n\in\mathcal{GP}$, and let $X=(v,x_3,\ldots,x_n)$. As in \eqref{eq:gp-derived-first-order}, let $c=\operatorname{ad}(X)(1)$ and $D_X=\operatorname{ad}(X)-P_c$. By \eqref{eq:gp-derived-series-action}, $\operatorname{ad}(X)(\mathcal{GP})\subseteq\mathcal U^{(2)}$. For $u\in\mathcal U^{(3)}$ and $a\in\mathcal{GP}$, we have $aD_X(u)=\operatorname{ad}(X)(au)-u\operatorname{ad}(X)(a).$ Since $u,\operatorname{ad}(X)(a)\in\mathcal U^{(2)}$, \eqref{eq:gp-derived-series-action} and \eqref{eq7.6} yield
		$$[aD_X(u),b,y_3,\ldots,y_n]\equiv[1,bu\operatorname{ad}(X)(a),y_3,\ldots,y_n].$$
		Taking $a=1$ and replacing $b$ by $ab$ also gives $[D_{X}(u),ab,y_3,\ldots,y_n]\equiv[1,abuc,y_3,\ldots,y_n].$ Putting $a=b,b=D_{X}(u),t=a$ in \eqref{eq7.5}, we obtain
		\begin{equation}\label{eq7.7}
			\begin{array}{llllll}
				[a,bD_{X}(u),y_3,\ldots,y_n]&=&[aD_{X}(u),b,y_3,\ldots,y_n]-[D_{X}(u),ab,y_3,\ldots,y_n]\\
				& & + [1,abD_{X}(u),y_3,\ldots,y_n]\\
				&\equiv&[1,b\bigl(u\operatorname{ad}(X)(a)-auc+aD_{X}(u)\bigr),
				y_3,\ldots,y_n]\\
				&=&[1,bD_{X}(au),y_3,\ldots,y_n].\\
			\end{array}
		\end{equation}
		
		Take $a=u$ in \eqref{eq7.7}. Since $u\in\mathcal U^{(2)}$, the left-hand side belongs to $\mathcal U$ by \eqref{eq:gp-derived-series-action}. As $D_{X}(u^2)=2uD_{X}(u)$, it follows that 
		\begin{equation}\label{eq7.8}
			[1,buD_{X}(u),y_3,\ldots,y_n]\in\mathcal U,\qquad b\in\mathcal{GP}.
		\end{equation}
		Replacing $b$ by $buD_{X}(u)$ in \eqref{eq7.7} now gives
		$$[a,buD_{X}(u)^2,y_3,\ldots,y_n]\equiv[1,buD_{X}(u)D_{X}(au),y_3,\ldots,y_n]\equiv0,$$
		where the last congruence follows from \eqref{eq7.8} with $bD_{X}(au)$ in place of $b$. Since $a,b,y_3,\ldots,y_n$ are arbitrary, skew-symmetry and Lemma~\ref{lem7.4} give $uD_{X}(u)^2\in\mathcal I_{\mathcal U}=0.$ By Lemma~\ref{lem7.2}, $\mathcal{GP}_{\mathcal A}$ is a domain. Hence $D_{X}(u)=0$ for every $u\in\mathcal U^{(3)}$, so $\operatorname{ad}(X)(u)=cu$ for $u\in\mathcal U^{(3)}.$ Taking $u=v$ and using skew-symmetry gives $cv=\operatorname{ad}(X)(v)=0$. If $v\ne0$, the domain property gives $c=0$. If $v=0$, then $\operatorname{ad}(X)=0$ by multilinearity. Thus $\operatorname{ad}(X)(\mathcal U^{(3)})=0$ in either case. It follows that $[\mathcal U^{(3)},\mathcal U^{(3)},\mathcal{GP},\ldots, \mathcal{GP}]=0,$ and hence, $\mathcal U^{(4)}=0$.
	\end{proof}
	
	The following lemma gives a sufficient condition for an $n$-Lie ideal of $\mathcal{GP}'$ to be contained in $Z(\mathcal{GP})$.
	
	\begin{lemma}\label{lem7.6}
		Every $n$-Lie ideal $\mathcal U$ of $\mathcal{GP}'$ satisfying $\mathcal U^{(2)}\subseteq Z(\mathcal{GP})$ is contained in $Z(\mathcal{GP})$.
	\end{lemma}
	
	\begin{proof}
		Fix $X=(x_1,\ldots,x_{n-1})$ with all $x_i\in\mathcal U$, we have
		$$\operatorname{ad}(X)(\mathcal{GP})\subseteq\mathcal{GP}',\qquad
		\operatorname{ad}(X)(\mathcal{GP}')\subseteq\mathcal U,\qquad
		\operatorname{ad}(X)(\mathcal U)\subseteq\mathcal U^{(2)}\subseteq Z(\mathcal{GP}).$$
		Since $\operatorname{ad}(X)$ annihilates $Z(\mathcal{GP})$, it follows that $\operatorname{ad}(X)^4=0$. Lemma~\ref{lem7.2} therefore gives $\operatorname{ad}(X)=0$.
		
		We now show that $\operatorname{ad}(Y)=0$ whenever $Y=(a_1,\ldots,a_s,u_1,\ldots,u_{n-1-s})$ with $a_i\in\mathcal{GP}',$ $u_i\in\mathcal U$ and $0\leq s\leq n-2.$ The case $s=0$ was proved above.  Suppose $1\leq s\leq n-2$ and the assertion holds for $s-1$. For $u\in\mathcal U$,  interchanging $u$ and $a_s$ in the brackets gives $\operatorname{ad}(Y)(u)=0$ by the induction hypothesis. Moreover, at least one entry of $Y$ lies in $\mathcal U$, so the ideal property gives $\operatorname{ad}(Y)(\mathcal{GP}')\subseteq\mathcal U$. Hence, 
		$$\operatorname{ad}(Y)^3(\mathcal{GP})\subseteq\operatorname{ad}(Y)^2(\mathcal{GP}')\subseteq\operatorname{ad}(Y)(\mathcal U)=0.$$
		Lemma~\ref{lem7.2} gives $\operatorname{ad}(Y)=0$, completing the induction.
		
		Finally, take
		$$Z=(u,a_1,\ldots,a_t,b_1,\ldots,b_{n-2-t}),\qquad u\in\mathcal U,\quad a_i\in\mathcal{GP},\quad b_i\in\mathcal{GP}'.$$
		We prove that $\operatorname{ad}(Z)=0$ for $0\leq t\leq n-2$. The case $t=0$ follows from the above induction with $s=n-2$. Suppose $t\geq1$ and the assertion holds for $t-1$. For $x\in\mathcal{GP}'$, interchanging $x$ and $a_t$ gives $\operatorname{ad}(Z)(x)=0$ by the induction hypothesis. Thus $\operatorname{ad}(Z)^2(\mathcal{GP})\subseteq\operatorname{ad}(Z)(\mathcal{GP}')=0,$ and Lemma~\ref{lem7.2} again gives $\operatorname{ad}(Z)=0$. Taking $t=n-2$, we obtain $[\mathcal U,\mathcal{GP},\ldots,\mathcal{GP}]=0$, as required.
	\end{proof}
	
	We now prove that the derived central quotient of $\mathcal{GP}$ is simple.
	
	\begin{theorem}
		The quotient $\mathcal{GP}' \big/ \bigl(\mathcal{GP}' \cap Z(\mathcal{GP})\bigr)$ is a simple $n$-Lie algebra.
	\end{theorem}
	
	\begin{proof}
		Let $\mathcal U$ be a proper $n$-Lie ideal of $\mathcal{GP}'$. By Lemma~\ref{lem7.5}, $\mathcal U^{(4)}=0$. The fundamental identity \eqref{eq2.1} ensures that each $\mathcal U^{(i)}$ is an ideal of $\mathcal{GP}'$. Applying Lemma~\ref{lem7.6} successively to $\mathcal U^{(3)}$, $\mathcal U^{(2)}$, and $\mathcal U$, we obtain $\mathcal U\subseteq\mathcal{GP}'\cap Z(\mathcal{GP}).$ Thus, the quotient has no nonzero proper ideals.
		
		It remains to show that the quotient is nonabelian. Suppose that its bracket vanishes. Then $(\mathcal{GP}')^{(2)}\subseteq \mathcal{GP}'\cap Z(\mathcal{GP}).$ Applying Lemma~\ref{lem7.6} to $\mathcal{GP}'$ itself, we obtain $\mathcal{GP}'\subseteq Z(\mathcal{GP})$. Thus, for every $X=(x_1,\ldots,x_{n-1})$ with $x_i\in\mathcal{GP}$, we have
		$$\operatorname{ad}(X)^2(\mathcal{GP})\subseteq \operatorname{ad}(X)(\mathcal{GP}')=0.$$
		Lemma~\ref{lem7.2} now gives $\operatorname{ad}(X)=0$ for every such $X$, contradicting the assumption that the bracket on $\mathcal{GP}$ is nonzero. Hence the quotient is nonabelian and, having no nonzero proper ideals, is simple.
	\end{proof} 
	
	\section{A formal Jacobian realization of the bracket of a simple generalized Poisson $n$-Lie algebra}
	
	As in Section \ref{sec7}, let $\mathcal{GP}$ be a unital simple generalized Poisson $n$-Lie algebra and let $\mathbb K$ be the field of fractions of its underlying associative algebra. We realize the underlying $n$-Lie algebra of $\mathcal{GP}$ as a subalgebra of $\mathbb K[[y_1,\ldots,y_n]]$ equipped with the Jacobian bracket. This realization induces an embedding of the simple $n$-Lie algebra $\mathcal{GP}'/\bigl(\mathcal{GP}'\cap Z(\mathcal{GP})\bigr)$ into the derived central quotient of the Jacobian algebra.
	
	Let $\mathcal V=\mathbb K\otimes_{\mathbb{F}}\mathcal{GP}$ and define the map $\varepsilon:\mathcal V\to\mathbb K$ by $c\otimes f\mapsto cf$. Extend the product and bracket of $\mathcal{GP}$ to $\mathcal V$ by $\mathbb K$-multilinearity and identify $\mathcal{GP}$ with its image under $f\mapsto 1\otimes f$. Define the $\mathbb K$-multilinear form $\pi:\mathcal V^n\to\mathbb K$ by $\pi(v_1,\ldots,v_n)=\varepsilon([v_1,\ldots,v_n])$.
	
	\begin{lemma}\label{lem8.1}
		The image of the map $\rho\colon\mathcal V\rightarrow \left(\bigwedge\nolimits_{\mathbb K}^{n-1}\mathcal V\right)^*,$ $v\mapsto\pi(v,-,\ldots,-),$ has dimension $n$ over $\mathbb K$.
	\end{lemma}
	
	\begin{proof} Set $\mathfrak m=\operatorname{Ker}(\varepsilon)$. Since $\pi\ne0$, we may choose $v_1,\ldots,v_n\in\mathcal V$ such that $p=\pi(v_1,\ldots,v_n)\ne0$. Then we have 
		$$\rho(v_i)(v_1,\ldots,\widehat{v_j},\ldots,v_n)=(-1)^{j-1}\delta_{ij}p, \quad 1\leq i,j\leq n.$$
		Thus, $\rho(v_1),\ldots,\rho(v_n)$ are linearly independent, and $\operatorname{dim}_{\mathbb K}\big(\operatorname{Im}(\rho)\big)\geq n$.
		
		Following \cite{MichorVaisman}, we use the Pl\"ucker relations to show that every nonzero form in $\rho(\mathfrak m)$ is decomposable. Since $\varepsilon$ is multiplicative, the generalized Leibniz identity~\eqref{eq2.4} gives $\rho(uv)=\varepsilon(u)\rho(v)+\varepsilon(v)\rho(u)-\varepsilon(uv)\rho(1)$ for $u,v\in\mathcal V.$
		In particular, $\mathfrak m^2\subseteq\operatorname{Ker}(\rho)$. Fix $a\in\mathfrak m$ and $b_1,\ldots,b_{n-2}\in\mathcal V$, and put
		$$X=(a,b_1,\ldots,b_{n-2}),\qquad Y=(a^2,b_1,\ldots,b_{n-2}).$$
		For $g\in\mathcal V$, \eqref{eq2.4} yields $\operatorname{ad}(Y)(g)\equiv 2\rho(a)(b_1,\ldots,b_{n-2},g)\,a \pmod{\mathfrak m^2}$. In particular, $\operatorname{Im}\big(\operatorname{ad}(Y)\big)$ $\subseteq\mathfrak m$. Applying $\varepsilon$ to \eqref{eq2.1}, we obtain
		$$0=\varepsilon\bigl(\operatorname{ad}(Y)([x_1,\ldots,x_n])\bigr)=\sum_{j=1}^n\pi(x_1,\ldots,x_{j-1},\operatorname{ad}(Y)(x_j),      x_{j+1},\ldots,x_n).$$
		Therefore
		$$\sum_{j=1}^n(-1)^{j-1}\rho(a)(b_1,\ldots,b_{n-2},x_j)\,\rho(a)(x_1,\ldots,\widehat{x_j},\ldots,x_n)=0.$$
		These are the Pl\"ucker relations for $\rho(a)$. To apply the decomposability criterion of~\cite{EastwoodMichor}, suppose that $\rho(a)\ne0$ and choose $e_1,\ldots,e_{n-1}$ such that $q=\rho(a)(e_1,\ldots,e_{n-1})\ne0$. Set
		$$\xi_i(v)=q^{-1}\rho(a)(e_1,\ldots,e_{i-1},v,e_{i+1},\ldots,e_{n-1}).$$
		For all $v_1,\ldots,v_{n-1}\in\mathcal V$, we have
		$$
		\rho(a)(v_1,\ldots,v_{n-1})
		=q\det\bigl(\xi_i(v_j)\bigr)_{i,j=1}^{n-1},
		$$
		so $\rho(a)=q\,\xi_1\wedge\cdots\wedge\xi_{n-1}$ on $\mathcal V$.
		
		For each $a\in\mathfrak m$ with $\rho(a)\ne0$, set
		$\mathcal E_a=\operatorname{span}_{\mathbb K}\{\xi_1,\ldots,\xi_{n-1}\},$
		where $\xi_1,\ldots,\xi_{n-1}$ are the factors in the decomposition
		of $\rho(a)$ above. We also have $$\mathcal E_a=\operatorname{Span}_{\mathbb K}\bigl\{\pi(a,v_2,\ldots,v_{n-1},-)\mid v_2,\ldots,v_{n-1}\in\mathcal V\bigr\}.$$
		Since $\mathfrak m$ has codimension one and $\operatorname{rank}_{\mathbb K}(\rho)\geq n$, the space $\rho(\mathfrak m)$ is nonzero. By the description of linear spaces of decomposable forms in~\cite{GrabowskiMarmo}, we have 
		$$\dim_{\mathbb K}\big(\sum_a\mathcal E_a\big)\leq n\qquad\text{or}\qquad\dim_{\mathbb K}\big(\bigcap_a\mathcal E_a\big)\geq n-2,$$
		where $a$ ranges over the elements of $\mathfrak m$ with $\rho(a)\ne0$.
		
		In the first case, $\mathcal E=\sum\limits_a\mathcal E_a$. If $v\in\mathcal E^\perp$, then $\pi(a,v,v_3,\ldots,v_n)=0$ for every $a\in\mathfrak m$ and all $v_3,\ldots,v_n\in\mathcal V$. Hence $\rho(v)$ induces a skew-symmetric $(n-1)$-form on
		$\mathcal V/\mathfrak m$. This quotient is one-dimensional and $n-1\geq2$, so $\rho(v)=0$. It follows that $$ \operatorname{dim}_{\mathbb K}\big(\operatorname{Im}(\rho)\big)\leq\dim_{\mathbb K}(\mathcal V/\mathcal E^\perp)=\dim_{\mathbb K}\mathcal E\leq n.$$
		
		In the second case, take $\xi\in\bigcap\limits_a\mathcal E_a$. For each $a\in\mathfrak m$ with $\rho(a)\ne0$, every element of
		$\mathcal E_a$ vanishes on $a$. Hence $\xi(a)=0$. Fix $b\in\mathfrak m$ with $\rho(b)\ne0$. If $\rho(a)=0$ for some $a\in\mathfrak m$, then $\rho(a+b)=\rho(b)\ne0$, so $\xi(a)=\xi(a+b)-\xi(b)=0$ as well. Thus, $\xi$ vanishes on $\operatorname{Ker}(\varepsilon)$, and consequently $\bigcap\limits_a\mathcal E_a\subseteq\mathbb K\varepsilon$. The lower bound $n-2$ forces $n=3$ and $\bigcap\limits_a\mathcal E_a=\mathbb K\varepsilon$. It follows that each nonzero $\rho(a)$ with $a\in\mathfrak m$ has $\varepsilon$ as a factor. In particular, $\pi(\mathfrak m,\mathfrak m,\mathfrak m)=0$.
		
		Write $\{f,g\}=[1,f,g]$ for $f,g\in\mathcal{GP}$. For $f,g,h\in\mathcal{GP}$, expand $\pi(f-\varepsilon(f)1,g-\varepsilon(g)1,h-\varepsilon(h)1)=0$. Since $\varepsilon$ restricts to the inclusion of $\mathcal{GP}_{\mathcal A}$ into $\mathbb K$, this gives
		$$[f,g,h]=f\{g,h\}-g\{f,h\}+h\{f,g\}.$$
		The binary bracket $\{-,-\}$ satisfies the Leibniz rule by \eqref{eq2.4}, while the Jacobi identity follows from \eqref{eq2.1} applied to $\big[1,f,[1,g,h]\big]$. 
		
		It is clear that there exist $f,g\in\mathcal{GP}$ with $\{f,g\}\ne0$. Define $D(h)=f\{g,h\}-g\{f,h\}$, so that $\operatorname{ad}(f,g)=D+P_{\{f,g\}}$.
		
		We compute $D\{a,b\}-\{D(a),b\}-\{a,D(b)\}$ in two ways. Applying \eqref{eq2.1} to $[f,g,[1,a,b]]$ gives $D\{a,b\}-\{D(a),b\}-\{a,D(b)\}=2\{f,g\}\{a,b\}.$ 
		Substituting the definition of $D$ and applying the Leibniz rule together with the fundamental identity, we obtain
		$$D\{a,b\}-\{D(a),b\}-\{a,D(b)\}=2\bigl(\{f,a\}\{g,b\}-\{f,b\}\{g,a\}\bigr).$$
		Thus,
		$$\{f,g\}\,\pi(x,y,z)=
		\det\begin{pmatrix}
			\varepsilon(x)&\varepsilon(y)&\varepsilon(z)\\
			\pi(1,f,x)&\pi(1,f,y)&\pi(1,f,z)\\
			\pi(1,g,x)&\pi(1,g,y)&\pi(1,g,z)
		\end{pmatrix},
		\quad x,y,z\in\mathcal V.$$
		which implies $\operatorname{dim}_{\mathbb K}\big(\operatorname{Im}(\rho)\big)\leq3=n$. This proves the lemma in both cases.
	\end{proof}
	
	By Lemma~\ref{lem8.1}, the quotient $\mathcal V/\operatorname{Ker}(\rho)$ has dimension $n$ over $\mathbb K$, and $\pi$ induces a nonzero skew-symmetric $n$-linear form on this quotient. Using inner derivations, we construct an embedding of the underlying $n$-Lie algebra of $\mathcal{GP}$ into the Jacobian $n$-Lie algebra on $\mathbb K[[y_1,\ldots,y_n]]$.
	
	\begin{theorem}
		There exist a Cantarini--Kac algebra $\mathcal S$ of type~$S$ and an embedding of $n$-Lie algebras $\Phi\colon\mathcal{GP}_{\mathcal L}\hookrightarrow\mathcal S$ that induces an embedding
		$$\frac{\mathcal{GP}'}{\mathcal{GP}'\cap Z(\mathcal{GP})}\hookrightarrow\frac{\mathcal S'}{\mathcal S'\cap Z(\mathcal S)}.$$
	\end{theorem}
	
	\begin{proof}
		Let $\mathcal S$ be the algebra $\mathcal B=\mathbb K[[y_1,\ldots,y_n]]$ equipped with the standard Jacobian bracket. As in the proof of Proposition~\ref{prop3.3}, this is an algebra of type~$S$. Choose $f_1,\ldots,f_n\in\mathcal{GP}$ such that $p=\pi(f_1,\ldots,f_n)\ne0$. Their images in $\mathcal V/\operatorname{Ker}(\rho)$ are linearly independent and hence form a basis by Lemma~\ref{lem8.1}.
		
		For $1\leq i\leq n$, define the $\mathbb K$-linear inner derivation $T_i$ of $\mathcal V$ by
		$$T_i(v)=p^{-1}[f_1,\ldots,f_{i-1},v,f_{i+1},\ldots,f_n].$$
		Since $T_i$ is a derivation, $G_i=\exp(y_iT_i)$ preserves the bracket on $\mathcal V[[y_1,\ldots,y_n]]$ and has inverse $\exp(-y_iT_i)$. Set $G=G_1\cdots G_n$ and define $\psi(f)=\varepsilon(Gf)$ for $f\in\mathcal{GP}$. Write $\widetilde G_i=G_1\cdots G_{i-1}$, with $\widetilde G_1=\operatorname{id}$, set
		$$C_i:=(\partial_{y_i}G)G^{-1}=\widetilde G_i T_i\widetilde G_i^{-1}.$$
		Extending $\pi$ to formal series,  we obtain
		$$\varepsilon(C_i v)=p^{-1}\pi(\widetilde G_i f_1,\ldots,\widetilde G_i f_{i-1},          v,\widetilde G_i f_{i+1},\ldots,\widetilde G_i f_n).$$
		It follows that $\varepsilon(C_i v)=0$ for every $v\in\operatorname{Ker}(\rho)$. Let $M=(\varepsilon(C_i f_j))_{i,j=1}^n$. Since $C_i(0)=T_i$ and $\varepsilon(T_i f_j)=\delta_{ij}$, we have $M(0)=I_n$. In particular, $\det (M)$ is a unit of $\mathcal B$.
		
		The following identity holds
		$$
		\det(M)\,\pi(v_1,\ldots,v_n)
		=
		p\det\bigl(\varepsilon(C_i v_j)\bigr)_{i,j=1}^n.
		$$
		Both sides define skew-symmetric $\mathbb K$-multilinear forms on $\mathcal V/\operatorname{Ker}(\rho)$ with values in $\mathcal B$. Evaluated at the ordered basis represented by $f_1,\ldots,f_n$, both forms take the value $p\det(M)$. This establishes the identity.
		
		Extending the identity to formal series and taking $v_j=Gg_j$, we obtain
		$$\psi([g_1,\ldots,g_n])=\pi(Gg_1,\ldots,Gg_n)=\frac{p}{\det(M)}\, [\psi(g_1),\ldots,\psi(g_n)]_{\mathrm J}.$$
		The weight $p/\det (M)$ is a unit. Composing $\psi$ with the change of variables used in the proof of Proposition~\ref{prop3.3} gives an $n$-Lie homomorphism $\Phi\colon\mathcal{GP}_{\mathcal L}\to\mathcal S$. Since $\Phi(f)(0)=\psi(f)(0)=f$, the map $\Phi$ is injective.
		
		Finally, if $f\in Z(\mathcal{GP})$, then $T_i(f)=0$ for every $i$, so $Gf=f$ and $\psi(f)=f$. The change of variables fixes constants, so $\Phi(f)=f\in\mathbb K1\subseteq Z(\mathcal S)$. Conversely, if $\Phi(f)\in Z(\mathcal S)$, then $\Phi([f,g_2,\ldots,g_n])=0$ for all $g_2,\ldots,g_n\in\mathcal{GP}$. By injectivity, $f\in Z(\mathcal{GP})$. Thus, $\Phi^{-1}(Z(\mathcal S))=Z(\mathcal{GP})$, and the restriction of $\Phi$ to $\mathcal{GP}'$ induces the asserted embedding.
	\end{proof}
	
	Let $\varphi\colon\mathcal L\hookrightarrow\mathcal S$ be an embedding of a simple $n$-Lie algebra $\mathcal L$ into an algebra $\mathcal S$ of type~$S$. Since $\mathcal L'=\mathcal L$, we have $\varphi(\mathcal L)=\varphi(\mathcal L')\subseteq\mathcal S'$. Moreover,
	$$\varphi(\mathcal L)\cap Z(\mathcal S)\subseteq Z\bigl(\varphi(\mathcal L)\bigr)=\varphi\bigl(Z(\mathcal L)\bigr)=0.$$
	Thus $\mathcal L$ embeds into $\mathcal S'/\bigl(\mathcal S'\cap Z(\mathcal S)\bigr)$. These embeddings, together with the realization of $P(H,t)$ as such a quotient in~\cite{COT}, motivate the conjecture.
	
	\noindent\textbf{Conjecture.}
	Let $n\geq 3$ and $\mathbb F$ be an algebraically closed field of characteristic zero. Every infinite-dimensional simple $n$-Lie algebra over $\mathbb F$ admits an $\mathbb F$-linear embedding of $n$-Lie algebras into the derived central quotient of a Cantarini--Kac algebra of type~$S$.
	
	\bigskip
	{\bf Funding} {{\ The third author was supported by the Basic Research Program of Jiangsu (BK20251784).}}
	\\[3mm]
	{\bf Data availability} {{\ Data sharing is not applicable to this article as no datasets were generated or analysed during
			the current study.}}
	\\[3mm]
	{\bf Conflict of interest} {{\ The authors have no competing interests to declare that are relevant to the content of this
			article.}}
	\\[3mm]
	{\bf AI Declaration} {{\ During the preparation of this manuscript, the authors used ChatGPT (OpenAI) to assist in drafting introduction, to refine the exposition of the proofs, and to edit the English throughout the
			manuscript. The authors reviewed and edited all AI-assisted output and take full responsibility for the final manuscript.}}

	\medskip
	
	\smallskip
	
	\noindent Luisa María Camacho Santana\\
	Department of Applied Mathematics I,
	School of Computer Engineering,
	University of Seville,
	Seville 41012, Spain\\
	Email: \texttt{lcamacho@us.es}
	
	\medskip
	\noindent Xinru Cao\\
	School of Mathematics and Statistics,
	Northeast Normal University,
	Changchun 130024, China\\
	Email: \texttt{caoxinru@nenu.edu.cn}
	
	\medskip
	\noindent Bakhrom A. Omirov\\
	Institute for Advanced Study in Mathematics,
	Harbin Institute of Technology,
	Harbin 150001, China;\\
	Suzhou Research Institute,
	Harbin Institute of Technology,
	Suzhou 215104, China\\
	Email: \texttt{omirovb@mail.ru}
	
	\medskip
	\noindent Yuhui Tan\\
	Institute for Advanced Study in Mathematics,
	Harbin Institute of Technology,
	Harbin 150001, China\\
	Email: \texttt{26B312001@stu.hit.edu.cn}

\begin{thebibliography}{99}
		
		\bibitem{AlekseevskyGuha}
		Alekseevsky D., Guha P.,
		\emph{On decomposability of Nambu--Poisson tensor},
		Acta Math. Univ. Comen., New Ser., \textbf{65}(1) (1996), 1--9.
		
		\bibitem{BaiLiWang}
		Bai R., Li Z., Wang W.,
		\emph{Infinite-dimensional $3$-Lie algebras and their connections to Harish-Chandra modules},
		Front. Math. China, \textbf{12}(3) (2017), 515--530.
		
		\bibitem{BaiWu}
		Bai R.-P., Wu Y.,
		\emph{Constructions of $3$-Lie algebras},
		Linear Multilinear Algebra, \textbf{63}(11) (2015), 2171--2186.
		
		\bibitem{CantariniKac}
		Cantarini N., Kac V.G.,
		\emph{Classification of simple linearly compact $n$-Lie superalgebras},
		Commun. Math. Phys., \textbf{298}(3) (2010), 833--853.
		
		\bibitem{CKPoisson}
		Cantarini N., Kac V.G.,
		\emph{Classification of linearly compact simple Nambu--Poisson algebras},
		J. Math. Phys., \textbf{57}(5) (2016), Article~051701, 18~pp.
		
		\bibitem{CNO}
		Cao X., Normatov Z., Omirov B.,
		\emph{Poisson $n$-Lie algebras: constructions and the structure of solvable algebras},
		preprint (2026).
		
		\bibitem{COT}
		Cao X., Omirov B.A., Tan Y.,
		\emph{The Pozhidaev and Cantarini--Kac constructions of simple $n$-Lie algebras: distinctions and realizations},
		preprint (2026).
		
		\bibitem{Az}
		de Azc\'arraga J.A., Izquierdo J.M.,
		\emph{$n$-ary algebras: a review with applications},
		J. Phys. A: Math. Theor., \textbf{43}(29) (2010), Article~293001, 117~pp.
		
		\bibitem{Dzhum}
		Dzhumadil'daev A.S.,
		\emph{Identities and derivations for Jacobian algebras},
		in \emph{Quantization, Poisson Brackets, and Beyond} (T.~Voronov, ed.),
		Contemp. Math., vol.~315, Amer. Math. Soc., Providence, RI, 2002, 245--278.
		
		\bibitem{EastwoodMichor}
		Eastwood M.G., Michor P.W.,
		\emph{Some remarks on the Pl\"ucker relations},
		Rend. Circ. Mat. Palermo (2), Suppl.~63 (2000), 85--88.
		
		\bibitem{Filippov}
		Filippov V.T.,
		\emph{$n$-Lie algebras},
		Sib. Math. J., \textbf{26}(6) (1985), 879--891.
		
		\bibitem{FilippovJacobian}
		Filippov V.T.,
		\emph{On $n$-Lie algebra of Jacobians},
		Sib. Math. J., \textbf{39}(3) (1998), 573--581.
		
		\bibitem{FilippovDelta}
		Filippov V.T.,
		\emph{On $\delta$-derivations of Lie algebras},
		Sib. Math. J., \textbf{39}(6) (1998), 1218--1230.
		
		\bibitem{Gautheron}
		Gautheron P.,
		\emph{Some remarks concerning Nambu mechanics},
		Lett. Math. Phys., \textbf{37}(1) (1996), 103--116.
		
		\bibitem{GrabowskiMarmo}
		Grabowski J., Marmo G.,
		\emph{Remarks on Nambu--Poisson and Nambu--Jacobi brackets},
		J. Phys. A: Math. Gen., \textbf{32}(23) (1999), 4239--4247.
		
		\bibitem{Hietarinta}
		Hietarinta J.,
		\emph{Nambu tensors and commuting vector fields},
		J. Phys. A: Math. Gen., \textbf{30}(3) (1997), L27--L33.
		
		\bibitem{JumaniyozovOmirov}
		Jumaniyozov D., Omirov B.,
		\emph{New examples of infinite-dimensional $n$-Lie algebras},
		Linear Multilinear Algebra, \textbf{71}(2) (2023), 206--225.
		
		\bibitem{Kasymov}
		Kasymov Sh.M.,
		\emph{Theory of $n$-Lie algebras},
		Algebra Logic, \textbf{26}(3) (1987), 155--166.
		
		\bibitem{Ling}
		Ling W.,
		\emph{On the structure of $n$-Lie algebras},
		Ph.D. thesis, Universit\"at-Gesamthochschule Siegen, Siegen, 1993.
		
		\bibitem{MarmoVilasiVinogradov}
		Marmo G., Vilasi G., Vinogradov A.M.,
		\emph{The local structure of $n$-Poisson and $n$-Jacobi manifolds},
		J. Geom. Phys., \textbf{25}(1--2) (1998), 141--182.
		
		\bibitem{MashurovTP}
		Mashurov F.,
		\emph{On the transposed Poisson $n$-Lie algebras},
		Commun. Algebra, published online (2026), 1--12.
		
		\bibitem{Mashurov}
		Mashurov F.,
		\emph{Simple $n$-Lie Poisson algebras},
		Eur. J. Math., \textbf{12}(2) (2026), Article~15.
		
		\bibitem{MichorVaisman}
		Michor P.W., Vaisman I.,
		\emph{A note on $n$-ary Poisson brackets},
		Rend. Circ. Mat. Palermo (2), Suppl.~63 (2000), 165--172.
		
		\bibitem{Nambu}
		Nambu Y.,
		\emph{Generalized Hamiltonian dynamics},
		Phys. Rev. D, \textbf{7}(8) (1973), 2405--2412.
		
		\bibitem{NuratdinovGaybullaev}
		Nuratdinov K.D., Gaybullaev R.Q.,
		\emph{On the $n$-Lie algebras of generalized Jacobian and Wronskian},
		Acta NUUz -- Exact Sciences, \textbf{2}(2.2) (2025), 99--104.
		
		\bibitem{Posner}
		Posner E.C.,
		\emph{Differentiably simple rings},
		Proc. Am. Math. Soc., \textbf{11}(3) (1960), 337--343.
		
		\bibitem{PozhidaevMonomial}
		Pozhidaev A.P.,
		\emph{Monomial $n$-Lie algebras},
		Algebra Logic, \textbf{37}(5) (1998), 307--322.
		
		\bibitem{PozhidaevQuotients}
		Pozhidaev A.P.,
		\emph{Simple quotient algebras and subalgebras of Jacobian algebras},
		Sib. Math. J., \textbf{39}(3) (1998), 512--517.
		
		\bibitem{PozhidaevCentral}
		Pozhidaev A.P.,
		\emph{Two classes of central simple $n$-Lie algebras},
		Sib. Math. J., \textbf{40}(6) (1999), 1112--1118.
		
		\bibitem{Takhtajan1}
		Takhtajan L.,
		\emph{On foundation of the generalized Nambu mechanics},
		Commun. Math. Phys., \textbf{160}(2) (1994), 295--315.
		
	\end{thebibliography}
\end{document}